\documentclass[12pt]{amsart}
\usepackage[margin=1in]{geometry}
\usepackage{amsmath,amssymb,amsthm,mathtools}
\usepackage{microtype}
\usepackage[colorlinks=true,linkcolor=blue,urlcolor=blue,citecolor=blue]{hyperref}

\numberwithin{equation}{section}
\newtheorem{theorem}{Theorem}[section]
\newtheorem{lemma}[theorem]{Lemma}
\newtheorem{proposition}[theorem]{Proposition}
\newtheorem{corollary}[theorem]{Corollary}
\theoremstyle{remark}
\newtheorem{remark}[theorem]{Remark}
\newcommand{\R}{\mathbb R}
\newcommand{\Om}{\Omega}
\newcommand{\Lop}{\mathcal L}
\newcommand{\ip}[2]{\langle #1,#2\rangle}

\title[Past swept domains and interior noncollapsing]{Past swept domains and interior noncollapsing of convex ancient flows with an elliptic homogeneous speed}

\author{Weimin Sheng}
\address{Weimin Sheng: School of Mathematical Sciences, Zhejiang University, Hangzhou 310058, China.}
\email{weimins@zju.edu.cn}
\author{Ye Zhu}
\address{Ye Zhu: School of Mathematical Sciences, Zhejiang University, Hangzhou 310058, China.}
\email{ye.zhu@zju.edu.cn}

\hypersetup{
  pdftitle={Past swept domains and interior noncollapsing of convex ancient flows with an elliptic homogeneous speed},
  pdfauthor={Weimin Sheng and Ye Zhu},
  pdfsubject={Convex ancient fully nonlinear curvature flows},
  pdfkeywords={Ancient solutions, fully nonlinear curvature flows, interior noncollapsing, past swept domains, entire solutions, homogeneous curvature speeds}
}


\date{}
\begin{document}

\begin{abstract}
We study smooth proper embedded convex ancient hypersurface flows with an elliptic, degree-one homogeneous speed. Under an upper bound for the linearization and a bound for the ratio of the norm of the second fundamental form to the speed, the enclosed domains exhaust either Euclidean space or a finite-width open slab backwards in time. Exhaustion of Euclidean space is equivalent to uniform interior noncollapsing. In the entire case, the noncollapsing constant depends only on the dimension and the two quantitative bounds and is uniform over speed functions and admissible cones satisfying those bounds. The result requires neither concavity nor a uniform positive lower ellipticity bound. The proofs use summable width increments and spatial $C^1$ compactness of boundary graphs. Affine-contact rigidity for the limiting graphs, together with an estimate for almost parallel normals, gives speed decay on the approximating flows. The implication from interior noncollapsing to entirety uses only the upper comparison of the speed with mean curvature. As an application, a single noncollapsing constant works for all strictly convex entire ancient flows driven by $\ell^p$-norm speeds with finite $p>1$.
\end{abstract}
\maketitle

\section{Introduction}\label{sec:intro}
Interior noncollapsing measures the size of a convex hypersurface's interior tangent balls relative to its curvature scale. For a flow with speed $G$, the natural scale-invariant quantity is $r_{\mathrm{in}}G$, where $r_{\mathrm{in}}(x,t)$ is the supremum of the radii of open balls in the enclosed domain tangent at $x$. A positive lower bound prevents portions of the hypersurface from approaching one another on scales much smaller than $G^{-1}$. For mean curvature flow, noncollapsing also underlies the local curvature estimates, convexity estimates, and global convergence theorem of Haslhofer and Kleiner~\cite{HK}. We characterize the regions swept out by convex ancient flows and relate this global geometry to uniform interior noncollapsing.

The noncollapsing theory for mean-convex mean curvature flow is closely tied to White's analysis of singularities and their limits~\cite{White2000,White2003}. For flows of closed mean-convex hypersurfaces, Sheng and Wang gave another proof of noncollapsing and smooth subsequential convergence of blow-up sequences at the first singular time, and obtained a noncollapsing constant depending only on the dimension for normalized limit flows~\cite{SW}. Andrews proved preservation of interior noncollapsing for compact mean-convex mean curvature flow~\cite{Andrews}. Andrews, Langford, and McCoy established corresponding preservation results for compact fully nonlinear flows, including interior noncollapsing for concave homogeneous speeds~\cite{ALM}.

We call the union of the past enclosed domains the \emph{past swept domain} and write
\[
 \mathcal U=\bigcup_{t\leq0}\Om_t.
\]
The flow is \emph{entire} if $\mathcal U=\R^{n+1}$. For mean curvature flow, Wang obtained the entire-or-strip alternative in the arrival-time formulation~\cite[Corollaries~2.1 and~2.2]{Wang}. The corresponding statement for the past swept domain appears in \cite[Theorem~1.3]{BLL}. Bourni, Langford, and Tinaglia constructed compact convex ancient pancakes that sweep out a slab~\cite{BLT}. Rengaswami and Langford constructed analogous slab-sweeping ancient solutions for a broad class of fully nonlinear speeds~\cite{LR}.

In the convex ancient mean curvature setting, Bourni, Langford, and Lynch proved the equivalence of entirety and interior noncollapsing, including the optimal estimate $r_{\mathrm{in}}H\geq1$~\cite[Theorem~1.2]{BLL}. Theorem~\ref{thm:main} gives the corresponding equivalence and a classification of the past swept domain for the fully nonlinear speeds considered here. The proof of slab exhaustion follows Wang's dyadic strategy~\cite{Wang} in the geometric form developed in \cite[Appendix~A]{BLL}.

Brendle and Naff localized the preservation estimate for mean curvature flow and observed that their argument adapts to positive, degree-one homogeneous, concave speeds with an upper bound for the linearization~\cite{BN}. Their local theorem propagates a two-point bound from an initial slice; their Corollary~3 also gives automatic noncollapsing for ancient mean curvature flows under cylindrical blow-down assumptions. Combining their estimate with Wang's cylindrical blow-down theorem gives automatic noncollapsing for the entire mean curvature flows considered in \cite[Theorem~1.3]{Wang}; see the discussion following \cite[Corollary~3]{BN}. Our proof combines entire exhaustion with affine-contact rigidity without relying on a concavity-based two-point differential inequality or cylindrical asymptotics. More recently, Bamler and Lai proved smoothness up to possible extinction, convexity, and noncollapsing for ancient unit-regular integral Brakke flows asymptotic to a multiplicity-one round shrinking cylinder~\cite[Definition~1.1 and Theorem~1.2]{BL}.

For fully nonlinear flows, Langford and Lynch obtained sharp one-sided curvature estimates, including inscribed curvature estimates for concave speeds~\cite{LL}. Their ancient inscribed curvature estimate~\cite[Proposition~6.4]{LL} assumes interior noncollapsing, compactness, normalized curvature vectors uniformly separated from the boundary of the admissible cone, and a volume-growth condition.

Under suitable structural assumptions on the speed, Lynch classified uniformly parabolic convex ancient flows of Type~I as shrinking spheres or cylinders, without assuming interior noncollapsing~\cite[Theorem~1.2]{Lynch}. For an appropriate class of fully nonlinear speeds, Cogo, Lynch, and Vi\v{c}\'anek Mart\'inez classified noncompact convex ancient flows that are noncollapsed and uniformly two-convex as shrinking cylinders or rotationally symmetric translating solitons~\cite[Theorem~1.1]{CLVM}. These results illustrate both the role of noncollapsing in ancient-solution theory and the different hypotheses under which it can be obtained or used.

\begin{theorem}\label{thm:main}
Fix $n\geq1$ and $K,\Lambda>0$. Let $\Gamma\subset\operatorname{Sym}(n)$ be an open orthogonally invariant cone. Let $G:\Gamma\to\R$ be smooth, orthogonally invariant, and homogeneous of degree one, with positive definite linearization at admissible matrices.
Let
\[
 M_t=\partial\Om_t,\qquad -\infty<t\leq0,
 \qquad \partial_tX=-G(A)\nu,
\]
be a smooth proper embedded convex ancient flow, with $A\in\Gamma$, $G(A)>0$, and outward normal $\nu$. Assume the pointwise bounds along the flow
\begin{equation}\label{eq:assumptions}
 0<\dot G^{ij}\leq K g^{ij},\qquad |A|\leq\Lambda G.
\end{equation}
Then the following hold.
\begin{enumerate}
\renewcommand{\labelenumi}{(\roman{enumi})}
\item The past swept domain $\mathcal U$ is either $\R^{n+1}$ or a finite-width open slab
\[
 \{y\in\R^{n+1}:a_-<\ip{y}{e}<a_+\}
\]
for some unit vector $e$ and real numbers $a_-<a_+$.
\item The flow is entire if and only if
\[
 \inf_{t\leq0}\inf_{x\in M_t} r_{\mathrm{in}}(x,t)G(x,t)>0.
\]
There is a constant $\alpha=\alpha(n,K,\Lambda)>0$ such that every entire flow satisfies
\[
 r_{\mathrm{in}}(x,t)G(x,t)\geq\alpha
 \qquad (x\in M_t,\ t\leq0).
\]
The constant is independent of the speed function and its admissible cone.
\end{enumerate}
\end{theorem}

The implication from uniform interior noncollapsing to entirety holds more generally for smooth proper embedded convex ancient flows with inward normal speed $0<G\leq KH$, as shown in Proposition~\ref{prop:noncollapsing-entire}. The quantitative estimate in Theorem~\ref{thm:main}(ii) gives the ball inclusion
\[
 B_{\alpha/G(x,t)}\bigl(x-\alpha G(x,t)^{-1}\nu(x,t)\bigr)
 \subset\Om_t
\]
throughout space-time. Equivalently, $\mu\leq\alpha^{-1}G$, where
\[
 \mu(x,t)=\sup_{y\in M_t\setminus\{x\}}
 \frac{2\ip{x-y}{\nu(x,t)}}{|x-y|^2}.
\]
The admissible cones in Theorem~\ref{thm:main} may omit some positive definite matrices.

\begin{remark}[Normalization of the speed]
Set $\widehat G=G/K$ and $s=Kt$. Then $\widehat X(\cdot,s)=X(\cdot,s/K)$ evolves with speed $\widehat G$, with bounds $0<D\widehat G\leq I$ and $|A|\leq K\Lambda\widehat G$ along the flow. The time change preserves the past swept domain and the inscribed radius of each corresponding slice. In the entire case, Theorem~\ref{thm:main}(ii) at $K=1$ gives
\[
 r_{\rm in}G=K r_{\rm in}\widehat G\geq K\alpha(n,1,K\Lambda).
\]
Thus the noncollapsing constant can be chosen in the form $K a(n,K\Lambda)$, where $a(n,\theta)=\alpha(n,1,\theta)>0$.
\end{remark}

The main compactness difficulty is the absence of a uniform positive lower ellipticity bound. The speeds $G_i$ may vary along a sequence. Spatial $C^1$ compactness gives limiting boundary graphs, and the common scalar height inequalities pass to these limits without extracting a limiting speed. The inequalities are uniformly parabolic on bounded-slope charts and yield affine-contact rigidity. Lemma~\ref{lem:parallel} then turns convergence of the normals on a fixed past graph cylinder into speed decay on the approximating flows.

Corollary~\ref{cor:eta} gives the concave example $G=H+\eta_0\sigma_2/H$. For $n\geq2$, Corollary~\ref{cor:powermean} gives a single constant $\alpha(n,1,\sqrt n)$ for all smooth proper embedded strictly convex entire ancient flows by $G_p(A)=(\operatorname{tr}A^p)^{1/p}$, simultaneously for every finite $p>1$.

Section~\ref{sec:prelim} supplies the geometric conventions and scalar comparisons. The remaining sections proceed as follows.
\begin{enumerate}
\item Section~\ref{sec:thin} shows that local thinness gives slab exhaustion. Planar section estimates and a comparison body give summable bounds for the increments of one fiber width. A sequence of large affine disks then determines the slab direction.
\item Sections~\ref{sec:curvature} and~\ref{sec:compactness} give local speed bounds and spatial $C^1$ graph compactness in the presence of a common interior ball. The limiting height inequalities make persistent supporting-plane contact rigid. Almost parallel normals then force speed decay on the original flows.
\item Section~\ref{sec:backward} applies these results to limits of the domains at a past time. This gives the classification of past swept domains and quantitative backward thickness in the entire case. A support-function estimate turns that thickness into local speed control near a point where $G=1$.
\item Section~\ref{sec:conclusion} uses this local control and a limit of the terminal domains to rule out vanishing inscribed radii. It also proves the converse using an inner sphere comparison. Section~\ref{sec:examples} gives two examples.
\end{enumerate}
\section{Geometric preliminaries and scalar speed comparisons}\label{sec:prelim}
This section records the geometric conventions, convex-set compactness, and space-time properness used below. The scalar comparisons in Section~\ref{subsec:scalar} are the speed comparisons needed for the barriers and the limiting height equations.

Unless stated otherwise, each flow below satisfies the speed assumptions and the smoothness, properness, embeddedness, convexity, admissibility, and positive-speed hypotheses of Theorem~\ref{thm:main}, together with the two quantitative pointwise bounds in \eqref{eq:assumptions}, on its stated time interval. Ancient existence and entire exhaustion are additional assumptions, stated where they are needed.

\subsection{Basic conventions and changes of scale}\label{subsec:conventions}
Throughout, $\Om_t$ is a possibly unbounded open convex domain with boundary $M_t$ and closure $\overline\Om_t$. For a Euclidean subspace $E$, let $B_r^E(x)$ be the open ball of radius $r$ about $x\in E$ in the induced metric. We use $B_r(z)$ for this notation in the ambient space $\R^{n+1}$ and $B_r^n(x)$ in a horizontal Euclidean base $\R^n$. With respect to the outward normal $\nu$, we set
\[
 h_{ij}=\langle D_i\nu,\partial_jX\rangle,\qquad
 A=(h_i{}^j),\qquad
 H=\sum_i\kappa_i,\qquad |A|^2=\sum_i\kappa_i^2.
\]
Here $g$ is the induced metric and $\kappa_i$ are the principal curvatures. Convexity of $\Om_t$ gives $A\geq0$. Strict convexity means $A>0$ everywhere. The derivative $D_i\nu$ is the ambient Euclidean derivative along $\partial_iX$, whereas $\nabla$ denotes the induced Levi--Civita connection. For graph functions, $D$, $D^2$, and $\Delta$ act on the Euclidean base variables. On the admissible cone $\Gamma$, the speed depends only on the principal curvatures and satisfies $G(\lambda A)=\lambda G(A)$ for $\lambda>0$.

Matrix expressions for $G$ and $DG$ are taken in a $g$-orthonormal frame.
We write $\dot G^{ij}=\partial G/\partial h_{ij}$, with $g$ fixed.
We also identify
$DG(A)$ with the symmetric matrix representing this linear functional
under the Frobenius pairing. For symmetric matrices in an orthonormal frame, our contraction convention is
\[
 B:C=\sum_{i,j}B_{ij}C_{ij}=\operatorname{tr}(BC).
\]
Thus
\[
 DG(A)[B]=\dot G^{ij}B_{ij},\qquad
 0<\dot G^{ij}\xi_i\xi_j\leq K g^{ij}\xi_i\xi_j
 \quad(\xi\ne0).
\]

The space-time interior and nesting statements below also hold for a smooth proper embedded convex flow with inward normal speed $0<G\leq KH$. For a flow on a time interval $J$, the set $\{(x,t):t\in J,\ x\in\Om_t\}$ is relatively open in $\R^{n+1}\times J$. To prove this, fix $x\in\Om_t$. The closed domain is the intersection of its supporting halfspaces at boundary points. If all outward normals agree, the domain is a halfspace, and $H=0$ contradicts $0<G\leq KH$. Choose two distinct outward normals $\nu_1,\nu_2$ and $n+1$ linearly independent directions $v$ in the open set $v\cdot\nu_1>0>v\cdot\nu_2$. For each such $v$, both rays from $x$ in directions $v$ and $-v$ hit the boundary in finite distance by the supporting inequalities. The resulting endpoints enclose $x$ in the interior of their convex hull.

Let $P_\sigma$ be the convex hull of these material points at time $\sigma$, and choose $r>0$ with $B_{2r}(x)\subset P_t$. The support functions $h_{P_\sigma}$ converge uniformly to $h_{P_t}$ on the unit sphere, since they are maxima of finitely many scalar products with continuously moving vertices. Hence $h_{P_\sigma}(\xi)\geq\langle x,\xi\rangle+r$ for every unit $\xi$ and nearby $\sigma$, giving $B_r(x)\subset\operatorname{int}P_\sigma\subset\Om_\sigma$.

We now prove global nesting, $\Om_t\subset\Om_s$ for $s<t$. Suppose $x\in\Om_t$ but $x\notin\Om_s$, and let $\tau$ be the left endpoint of the component of interior times in $[s,t]$ containing $t$. The relative openness just established and the assumption at $s$ exclude $x\in\Om_\tau$. If $x$ were outside $\overline\Om_\tau$, the strict supporting halfspace inequality separating it at its nearest boundary point would persist at nearby times. Thus $x=X(q,\tau)$ for a boundary point with material parameter $q$. The function
\[
 f(\sigma)=\langle x-X(q,\sigma),\nu(q,\sigma)\rangle
\]
satisfies $f(\tau)=0$ and $f'(\tau)=G(X(q,\tau),\tau)>0$. The corresponding supporting halfspace then excludes $x$ just after $\tau$, a contradiction.

If $p\in M_{t_0}$, the local boundary graph over the tangent plane at $p$ moves inward with positive speed there. Thus $p\in\Om_t$ for $t<t_0$ sufficiently close to $t_0$, and nesting gives $p\in\Om_t$ for every earlier time.

For an ancient flow, nesting makes $\mathcal U$ open and convex and gives $\bigcup_{t\leq b}\Om_t=\mathcal U$ for every finite $b\leq0$. In the entire case, a finite subcover by past domains puts every compact subset of $\R^{n+1}$ in $\Om_t$ for all sufficiently negative $t$.

We repeatedly translate a point $(p,t_0)$ to $(0,0)$ and use
\begin{equation}\label{eq:scaling}
 \widetilde X=\lambda(X-p),\qquad
 \widetilde t=\lambda^2(t-t_0),\qquad
 \widetilde A=\lambda^{-1}A,\quad
 \widetilde G=\lambda^{-1}G,\quad
 \widetilde r_{\rm in}=\lambda r_{\rm in}.
\end{equation}
Homogeneity preserves the evolution equation, and its derivative is degree zero, so both quantitative assumptions are preserved. In particular $r_{\rm in}G$ is invariant, and taking $\lambda=G(p,t_0)$ normalizes the marked speed to one.

\subsection{Recession directions and boundary graphs}\label{subsec:recession}
For a nonempty closed convex set $C$, its \emph{recession cone} is
\[
 \operatorname{rec}(C)=\{v:x+av\in C\text{ for all }x\in C,\ a\geq0\}.
\]
The recession cone of a bounded convex body is $\{0\}$, whereas that of the slab $\R^n\times[a,b]$ is $\R^n\times\{0\}$. A single ray suffices to show that $v\in\operatorname{rec}(C)$. If $x_0+sv\in C$ for every $s\geq0$, then, for $s>a$,
\[
 (1-a/s)x+(a/s)(x_0+sv)\in C
 \quad\longrightarrow\quad x+av\in C.
\]
Convexity gives the inclusion and closedness gives the limit. This criterion will let us propagate recession directions by comparison with translated balls.

In particular, if $C$ contains a complete affine subspace $P$, every vector in its direction space $P-P$ is a recession direction. Since this space contains the opposite of each of its vectors, $C$ is invariant under translations parallel to $P$. If $C=\overline E$ for an open convex set $E$, then $E=\operatorname{int}C$ and the invariance passes to $E$. Indeed, each point outside $E$ can be separated from $E$ by a closed halfspace, so it cannot be interior to $\overline E$.

Fix a unit vector $e$ and write points as $x+ze$, with $x\in e^\perp$. The projection $D=\pi_{e^\perp}(\Om)$ is open and convex. A fiber over $x\in D$ is an open interval. If neither $e$ nor $-e$ is a recession direction of $\overline\Om$, both endpoints are finite: an infinite endpoint would produce a ray in the closed set, and hence a recession direction. Write these endpoints as $g^-(x)$ and $g^+(x)$. Convex combinations of boundary points give, for $x,y\in D$ and $0\leq\theta\leq1$,
\[
 \begin{aligned}
 g^+(\theta x+(1-\theta)y)
 &\geq\theta g^+(x)+(1-\theta)g^+(y),\\
 g^-(\theta x+(1-\theta)y)
 &\leq\theta g^-(x)+(1-\theta)g^-(y).
 \end{aligned}
\]
Thus $g^-$ is convex and $g^+$ is concave.

All boundary charts are taken over the \emph{interior} of the projection. At a finite endpoint over an interior projected point, the normal cannot be horizontal: a horizontal normal would support $D$ at that interior point. Thus the implicit function theorem gives a smooth graph. For an upper graph $z=u(x)$, put $v=\sqrt{1+|Du|^2}$. Then
\begin{equation}\label{eq:graphgeometry}
 \nu=\frac{(-Du,1)}v,\qquad
 g_{ij}=\delta_{ij}+u_i u_j,\qquad
 h_{ij}=-\frac{u_{ij}}v,\qquad D^2u\leq0.
\end{equation}
In particular convexity of the domain corresponds to concavity of its upper graph.
We write the inverse graph metric as
\begin{equation}\label{eq:graphprojection}
 P(p)=(I+p\otimes p)^{-1}
     =I-\frac{p\otimes p}{1+|p|^2},\qquad
 (g^{ij})=P(Du).
\end{equation}

\subsection{Local Hausdorff convergence and interior balls}
For a nonempty closed set $C$, write $d_C(x)=\operatorname{dist}(x,C)$. Our convention for local Hausdorff convergence is
\[
 C_i\longrightarrow C
 \quad\Longleftrightarrow\quad
 \sup_{x\in B_R(0)}|d_{C_i}(x)-d_C(x)|\longrightarrow0
 \quad\text{for every }R<\infty.
\]
\begin{lemma}[Convex-set compactness and interior persistence]\label{lem:convexcompact}
Let $C_i\subset\R^{n+1}$ be nonempty closed convex sets with $\sup_i d_{C_i}(0)<\infty$. A subsequence converges locally in the Hausdorff sense to a nonempty closed convex set $C$. Whenever $C_i\to C$, every convergent sequence $x_i\in C_i$ has its limit in $C$, and every $x\in C$ is approximated by such a sequence. Moreover,
\[
 K_0\Subset\operatorname{int}C
 \quad\Longrightarrow\quad
 K_0\subset\operatorname{int}C_i
 \quad\text{for all sufficiently large }i.
\]
Every convergent sequence $y_i\in\partial C_i$ has its limit in $\partial C$. If $\operatorname{int}C\ne\varnothing$, every $y\in\partial C$ is approximated by points $y_i\in\partial C_i$ for all sufficiently large $i$. If in addition $\partial C\ne\varnothing$, then $\partial C_i\to\partial C$ locally in the Hausdorff sense.
\end{lemma}
\begin{proof}
Distance functions are $1$-Lipschitz. Since $d_{C_i}(0)$ is bounded, a diagonal Arzel\`a--Ascoli argument gives a locally uniform subsequential limit $d$. This is again a distance function: nearest points to a fixed $x$ remain bounded, so a convergent subsequence of them gives $y$ with $d(y)=0$ and $|x-y|=d(x)$; conversely the Lipschitz property gives $d(x)\leq|x-y|$ whenever $d(y)=0$. The zero set $C=\{d=0\}$ is nonempty and convex, because points of $C$ can be approximated by points of $C_i$ and their segments remain in $C_i$.

Local uniform convergence of the distance functions proves both point-approximation statements. To prove interior persistence, a contrary sequence $x_i\in K_0\setminus\operatorname{int}C_i$ has, after passing to a subsequence, a limit $x\in\overline{K_0}\subset\operatorname{int}C$ and separating unit normals $v_i$ such that
\[
 \langle y-x_i,v_i\rangle\leq0\qquad(y\in C_i).
\]
Passing to a subsequence and approximating points of $C$ yields the same inequality for $C$ at $x$, contradicting that $x$ is interior.

If $y_i\in\partial C_i$ converges to $y$, then $y\in C$ by point convergence. If $y$ were interior to $C$, interior persistence would place a closed ball about $y$ inside $\operatorname{int}C_i$ for all sufficiently large $i$, contradicting $y_i\in\partial C_i$.

Now suppose $y\in\partial C$ and $\operatorname{int}C\ne\varnothing$. Every ball about $y$ contains an interior point of $C$ (take a point on a segment from $y$ to an interior point) and a point outside $C$. For all sufficiently large $i$, the interior point lies in $\operatorname{int}C_i$ by interior persistence and the exterior point lies outside $C_i$ by distance convergence. Their segment meets $\partial C_i$ within the ball. Hence $d_{\partial C_i}(y)\to0$, and nearest boundary points converge to $y$.

If $C$ has nonempty interior and nonempty boundary, these two boundary-point statements give convergence of the boundary distance functions. For a fixed $x$, approximating a nearest point of $\partial C$ gives $\limsup_i d_{\partial C_i}(x)\leq d_{\partial C}(x)$. Nearest points of $\partial C_i$ to $x$ then stay bounded, and their subsequential limits lie in $\partial C$, giving the reverse $\liminf$ inequality. The $1$-Lipschitz bounds make this convergence locally uniform.
\end{proof}

In particular, an interior ball in the limit yields a slightly smaller common ball in the approximating domains.

Local Hausdorff convergence allows dimensional collapse:
$\R^n\times[-i^{-1},i^{-1}]$ converges to $\R^n\times\{0\}$. Section~\ref{sec:compactness} establishes the additional graph convergence used below.

\subsection{Properness and maximum principles on bounded restrictions}
Properness of $X_t$ means that the inverse image of every compact ambient set is compact. The following lemma supplies the corresponding statement over a compact time interval.

\begin{lemma}[Space-time properness]\label{lem:spacetimeproper}
Let $X:M\times J\to\R^{n+1}$ be a flow satisfying the standing hypotheses above on a time interval $J$. For every compact interval $[a,b]\subset J$ and every $R<\infty$,
\begin{equation}\label{eq:spacetimeproper}
 \{(q,t):t\in[a,b],\ |X(q,t)|\leq R\}\quad\hbox{is compact}.
\end{equation}
\end{lemma}
\begin{proof}
Choose $B_r(z)\subset\Om_b$; nesting retains it for all $t\in[a,b]$. Consider $t_j\to t_*$ and $X(q_j,t_j)=x_j\to x_*$. Every fixed material point $q$ supplies a smoothly varying support inequality
\[
 \langle x_j-X(q,t_j),\nu(q,t_j)\rangle\leq0.
\]
Taking limits for every $q$ puts $x_*$ in $\overline\Om_{t_*}$, the intersection of its supporting halfspaces. If $x_*\in\Om_{t_*}$, the relative openness proved in Section~\ref{subsec:conventions} would give $x_j\in\Om_{t_j}$ for all sufficiently large $j$, contradicting $x_j\in M_{t_j}$. Hence $x_*\in M_{t_*}$.

At this finite boundary point,
$\langle X-z,\nu\rangle\geq r$. Radial projection about $z$ is therefore transverse to the boundary. A smooth material chart at $(x_*,t_*)$ represents nearby boundaries as radial graphs on one fixed angular patch. Convexity makes the finite boundary endpoint on each ray from $z$ unique. Thus $x_j$, for large $j$, belongs to that same material chart and $q_j$ cannot escape. This proves \eqref{eq:spacetimeproper}.
\end{proof}

Cutoffs supported in bounded ambient regions consequently attain their space-time extrema on compact restrictions. On each compact restriction, the smooth coefficients are bounded and uniformly elliptic, so the classical local maximum principle applies. At the right endpoint of a time interval, the maximum principle uses the time derivative from the left.

\subsection{Scalar comparisons and inner barriers}\label{subsec:scalar}
With $K$ as in \eqref{eq:assumptions}, Euler's identity and the curvature--speed bound give
\begin{equation}\label{eq:ell}
 c=\frac1{\sqrt n\Lambda},\qquad cH\leq G\leq KH
 \quad\hbox{along the flow}.
\end{equation}
Indeed $H\leq\sqrt n|A|\leq\sqrt n\Lambda G$, while differentiating $G(sA)=sG(A)$ at $s=1$ gives
$G=\dot G^{ij}h_{ij}\leq KH$. The inequality uses $A\geq0$.

The following inner comparison applies to smooth proper embedded convex flows with inward normal speed $0<G\leq KH$. Let $E_t$ be a smooth family of compact strictly convex bodies, with inward normal speed $V$ and mean curvature $H_{\rm bar}$. If $E_a\subset\Om_a$ and $V\geq2KH_{\rm bar}$, then $E_t\subset\Om_t$ throughout the common interval of smooth existence after $a$.

Relative openness of the space-time interior from Section~\ref{subsec:conventions} and smooth variation of the compact barriers make strict containment open in time. If it fails, let $t_*$ be its first failure time. Passing to the limit in the supporting halfspace inequalities of the solution gives $E_{t_*}\subset\overline\Om_{t_*}$, so the two boundaries meet.

At a first contact the outward normals agree. Write the boundaries as local upper graphs $u_{\rm bar}$ and $u_{\rm flow}$ over the common tangent plane. By convexity these graphs are upper endpoints of their fibers. The difference $w=u_{\rm flow}-u_{\rm bar}$ is nonnegative up to contact and vanishes there, so $w_t\leq0$ and $D^2w\geq0$ at contact. The two gradients vanish there, and the second fundamental forms of the graphs therefore satisfy $A_{\rm bar}\geq A_{\rm flow}$. In particular $H_{\rm bar}\geq H_{\rm flow}>0$. The graph speed and the upper comparison give at this point
\[
 w_t=V-G\geq2KH_{\rm bar}-KH_{\rm flow}
 \geq KH_{\rm bar}>0,
\]
a contradiction. The comparison uses $G\leq KH$ along the original flow and applies to auxiliary barriers irrespective of whether their curvature matrices belong to $\Gamma$.

In particular, the round barrier with fixed center and $V=2KH_{\rm bar}$ satisfies
\begin{equation}\label{eq:spheres}
 r'=-2nK/r,\qquad r(t)^2=r(t_1)^2-4nK(t-t_1).
\end{equation}
If the initial open ball is contained in the domain, apply comparison to concentric closed balls of smaller initial radii and let the radii increase to the given one. This retains the open comparison ball at each time for which its radius in \eqref{eq:spheres} remains positive.
\section{Thin ancient flows and slab exhaustion}\label{sec:thin}
Lemma~\ref{lem:thin} extends the slab estimate of
\cite[Proposition~4.1]{BLL} to the flows considered here, following the
geometric argument in \cite[Appendix~A]{BLL}. A smooth proper embedded
convex ancient flow with $0\in\Om_0$ and
$\Om_{-1}\cap B_R(0)\subset\{|z|\leq\beta\}$ sweeps out a finite-width
open slab for suitable $\beta>0$ and $R<\infty$.
Throughout this section, the only assumptions on the inward normal
speed are the scalar comparisons $0<cH\leq G\leq KH$ for constants
$c,K>0$. The local speed estimates in Section~\ref{sec:curvature} also
use degree-one homogeneity and the bound on the linearization.
Thinness first produces a large disk
inside the domain.  A comparison body shows that a sheet above such a
disk cannot move very far in a short time.  Finally, the scalar graph
inequality bounds the total increase of the width on successive time
intervals.  Summability bounds one vertical fiber of the past swept
domain, while the affine disks grow to a complete hyperplane in its
closure.

\subsection{Double graphs and scalar inequalities}

We use backward time $\tau=-t$ and write an ambient point as $(x,z)$,
where $x\in\R^n$ and the vertical direction is $e_z$.  We first
justify the use of two boundary graphs for the possibly unbounded
domains, and then derive the width and planar section estimates used
below.

\medskip
\emph{Persistence of recession directions.}
The recession cone is constant on every finite time interval:
\[
 \operatorname{rec}(\overline\Om_s)
 =\operatorname{rec}(\overline\Om_t),\qquad s<t.
\]
To prove this, fix $s<t$ and choose a ball $B_r(z_0)\subset\Om_t$.  Nesting
retains this same ball at every time in $[s,t]$.  If $v$ is a
recession direction of $\overline\Om_s$, translating the ball along
that direction gives
\[
 B_r(z_0+av)\subset\Om_s\qquad(a\geq0).
\]
Indeed, the translated open ball is contained in the closed convex
set and is therefore contained in its interior.  By
\eqref{eq:spheres}, an inner sphere starting with radius $r$ has
radius at least $r/2$ after any elapsed time
\[
 0\leq\delta\leq\delta_0:=\frac{3r^2}{16nK}.
\]
Comparison applies to each translated ball separately, so the whole
ray of centers $z_0+av$ remains in the domain at the next time.
The ray criterion in Section~\ref{subsec:recession} then makes $v$ a
recession direction there as well.

To continue, subdivide $[s,t]$ into finitely many intervals of length
at most $\delta_0$.  At each new starting time, nesting still gives
the original ball $B_r(z_0)$, and the recession direction just
obtained gives all its translates $B_r(z_0+av)$.  Thus every step
starts with the same radius $r$.  Induction proves persistence of
$v$ until $t$.  Conversely, a recession ray at time $t$ is contained
in $\overline\Om_s$ by nesting; the same ray criterion gives the
reverse inclusion.

\medskip
\emph{Double graphs and vertical fiber width.}
Under the thinness hypothesis of Lemma~\ref{lem:thin}, we have
$0\in\Om_{-1}$ and
$\Om_{-1}\cap B_R(0)\subset\{|z|\leq\beta\}$, with
$R>\beta$.  Neither vertical recession direction is possible:
its ray from the origin would contain a point with
$\beta<|z|<R$, contradicting this inclusion.  The preceding
argument excludes both directions at every finite time.  Define the
open horizontal projection
\[
 D_\tau:=\pi_{\R^n}(\Om_{-\tau}).
\]
Section~\ref{subsec:recession} supplies finite, smooth endpoint graphs,
with $g^+$ concave and $g^-$ convex, such that
\[
 \Om_{-\tau}
 =\{(x,z):x\in D_\tau,\ g^-(x,\tau)<z<g^+(x,\tau)\}.
\]
The \emph{vertical fiber width} is the positive concave function
\[
 W(x,\tau)=g^+(x,\tau)-g^-(x,\tau),\qquad x\in D_\tau.
\]
The endpoint graphs are locally smooth in space and time.  Nesting gives
$D_{\tau_1}\subset D_{\tau_2}$ for $\tau_1\leq\tau_2$, and
$g^+_\tau\geq0$ and $g^-_\tau\leq0$ wherever they are defined.

For the upper graph, the normal component of its backward velocity
$g^+_\tau e_z$ equals $G$.  Using \eqref{eq:graphgeometry} gives
\[
 g^+_\tau\langle\nu,e_z\rangle=G,
 \qquad
 g^+_\tau=\sqrt{1+|Dg^+|^2}\,G.
\]
With $P$ as in \eqref{eq:graphprojection}, tracing the second
fundamental form gives
\[
 H=-\frac{P(Dg^+):D^2g^+}
              {\sqrt{1+|Dg^+|^2}}.
\]
The upper speed comparison therefore yields
\[
 0\leq g^+_\tau
 \leq K\sqrt{1+|Dg^+|^2}\,H
 =K P(Dg^+):(-D^2g^+)
 \leq K(-\Delta g^+).
\]
For the last inequality, $-D^2g^+\geq0$ by concavity and
$0<P(p)\leq I$ for every $p$.  Reversing the vertical direction turns
the lower graph into the upper graph $-g^-$ and gives
$0\leq-g^-_\tau\leq K\Delta g^-$.  Adding the two estimates
now proves
\begin{equation}\label{eq:widthpde}
 0\leq W_\tau\leq K(-\Delta W).
\end{equation}

\medskip
\emph{Area growth of planar sections.}
Let a fixed affine two-plane $\Sigma$
meet the domain through an interior point.  At a boundary point of
the section put $b=|\operatorname{proj}_{\Sigma}\nu|$, where the
projection is onto the direction space of $\Sigma$.  If $b=0$,
the supporting hyperplane there would contain all of $\Sigma$,
including the chosen interior point, a contradiction.  Thus the
intersection is transverse, and its outward planar unit normal is
$\operatorname{proj}_{\Sigma}\nu/b$.

Let $V$ denote the section's forward inward normal speed.  Its
velocity has scalar product $-Vb$ with $\nu$: any component
tangent to the section is also tangent to the hypersurface.
Since this scalar product must equal the hypersurface's normal
velocity $-G$, we obtain $V=G/b$.  To compute the curvature,
parametrize the section by arc length and let $v$ be its unit
tangent.  Differentiating $\langle v,\nu\rangle=0$ gives
\[
 \langle D_vv,\nu\rangle=-h(v,v).
\]
If $\kappa\geq0$ is its planar curvature, then
$D_vv=-\kappa\operatorname{proj}_{\Sigma}\nu/b$; hence
$\kappa b=h(v,v)$.  Since $A\geq0$ gives $h(v,v)\leq H$,
the lower speed comparison proves
\begin{equation}\label{eq:section-speed}
 V=\frac{G}{b}\geq c\frac{h(v,v)}{b}=c\kappa.
\end{equation}
For a bounded half-section obtained by cutting with a fixed line,
the area variation in backward time is the integral of $V$ over
its curved boundary.  The straight cut has zero normal velocity;
the motion of its endpoints adds no term to this boundary integral.
Consequently
\[
 \frac{d}{d\tau}\operatorname{Area}(\text{half-section})
 =\int_{\text{curved boundary}}V\,ds
 \geq c\int_{\text{curved boundary}}\kappa\,ds.
\]
The last integral is the turning angle along that boundary arc.

\subsection{Affine disks and vertical displacement}

The following lemma adapts the planar area and convex-hull argument of
\cite[Lemma~A.1]{BLL}.
\begin{lemma}[Large affine disks]\label{lem:disk}
Suppose $|Dg^\pm(0,\tau)|\leq1$ for
$\tau_0\leq\tau\leq\tau_1$, and $0\in D_\tau$
throughout this interval.  There is an affine function
$\ell(x)=b+v\cdot x$, with $|v|\leq1$, lying between the two graphs
at time $\tau_1$ over the horizontal disk centered at $0$ of radius
\[
 \frac{\gamma_n c(\tau_1-\tau_0)}{W(0,\tau_1)},
 \qquad \gamma_n=\frac{\pi}{16\sqrt n}.
\]
One can take $v=Dg^+(0,\tau_1)$ and
$b=(g^+(0,\tau_1)+g^-(0,\tau_1))/2$.
\end{lemma}
\begin{proof}
We first obtain a long interval in each coordinate direction, and then
take their convex hull.  Work in the plane spanned by $e_i,e_z$, and
reverse $e_i$ if necessary so that $W_i(0,\tau_1)\leq0$.  Let
$(-\sigma,\rho)$ be the projection of the section at $\tau_1$;
either endpoint is allowed to be infinite.  Write
$W_0=W(0,\tau_1)>0$ and $\Delta\tau=\tau_1-\tau_0$.

If one of the two extents is finite, the corresponding closed
half-section is compact.  Indeed, the tangent-line inequalities at the
cut $x_i=0$ bound both graph heights on any bounded horizontal
interval.  The half-sections at earlier backward times are contained
in the final one and are compact as well.  On the curved boundary of a
right half-section, the total turning angle is
\[
 \theta_+=\pi+\arctan g_i^+(0,\tau)
                    -\arctan g_i^-(0,\tau)\geq\frac\pi2.
\]
The left half-section has turning angle
$\theta_-=2\pi-\theta_+\geq\pi/2$.  By \eqref{eq:section-speed}, the backward
area derivative of either finite half-section is at least $c\pi/2$.
Integration gives final half-area at least $\pi c\Delta\tau/2$.

Concavity and $W_i(0,\tau_1)\leq0$ give $W(x_i)\leq W_0$ on
the right, so its area, when finite, is at most $W_0\rho$.  If
$\rho<\infty$, nonnegativity of $W$ and its tangent-line bound imply
$W_i(0,\tau_1)\geq-W_0/\rho$.  Consequently
\[
 W(-s)\leq W_0(1+s/\rho)\qquad(0\leq s<\sigma).
\]
When $\sigma\leq\rho<\infty$, the left area is therefore at most
$W_0\sigma+W_0\sigma^2/(2\rho)\leq3W_0\sigma/2$.
If $\rho=\infty$, nonnegative concavity instead forces
$W_i(0,\tau_1)=0$, and a finite left area is at most $W_0\sigma$.
Comparing these area bounds shows, in all cases, that
\begin{equation}\label{eq:section-extents}
 \min\{\rho,\sigma\}\geq
       \frac{\pi c\Delta\tau}{4W_0}.
\end{equation}

It remains to place a straight interval at the same height in each
section.  Subtract $v_i x_i$ from the two graphs, where
$v_i=g_i^+(0,\tau_1)$, and call the resulting functions $a,b_-$.
Put $a_0=a(0)$, $b_0=b_-(0)$ and $m=b_-'(0)=-W_i(0,\tau_1)\geq0$,
so $a_0-b_0=W_0$. Since $a'(0)=0$, the tangent-line inequalities give
\[
 b_0+mx_i\leq b_-(x_i)\leq a(x_i)\leq a_0
 \qquad(-\sigma<x_i<\rho).
\]
For $0<x_i<\rho$ this gives $mx_i\leq W_0$, hence $m\leq W_0/\rho$
with $1/\infty=0$. In particular, if
$\rho=\infty$, then $m=W_i(0,\tau_1)=0$.
Take finite truncation points $R_+\in(0,\rho)$ and $-R_-\in(-\sigma,0)$.
Their values satisfy
\[
 b_0\leq b_-(R_+)\leq a(R_+)\leq a_0,\qquad
 b_0-mR_-\leq b_-(-R_-)\leq a(-R_-)\leq a_0.
\]
The chord inequalities give
\[
 \begin{aligned}
 a(s)&\geq a_0-W_0s/R_+, & b_-(s)&\leq b_0+W_0s/R_+
     &&(0\leq s\leq R_+),\\
 a(-s)&\geq a_0-W_0s/R_--ms, & b_-(-s)&\leq b_0+W_0s/R_-
     &&(0\leq s\leq R_-).
 \end{aligned}
\]
Taking $R_+\uparrow\rho$ and $R_-\uparrow\sigma$ and using
$m\leq W_0/\rho$ gives, on the right,
\[
 a(s)\geq a_0-W_0s/\rho,
 \qquad b_-(s)\leq b_0+W_0s/\rho,
\]
and, on the left,
\[
 a(-s)\geq a_0-W_0s(1/\sigma+1/\rho),
 \qquad b_-(-s)\leq b_0+W_0s/\sigma.
\]
Thus $(a_0+b_0)/2$ lies between the two graphs whenever
$|x_i|\leq\min\{\rho,\sigma\}/4$.

By \eqref{eq:section-extents}, each coordinate interval has projected
half-length at least $\pi c\Delta\tau/(16W_0)$ and lies in the
same affine plane $z=b+v\cdot x$.  Their convex hull contains the
graph of this plane over the horizontal ball of radius
$\pi c\Delta\tau/(16\sqrt n W_0)$.  This proves the assertion.
Finally, the affine parametrization $x\mapsto(x,b+v\cdot x)$ does
not decrease lengths.  Its image over a horizontal ball of radius $L$
therefore contains the intrinsic disk of radius $L$ in that plane,
centered at $(0,b)$.
\end{proof}

The next lemma supplies the first disk using only local thinness.  The
time interval between $-1/2$ and $0$ forces each planar section to have
enough area to survive; its small vertical height then forces a large
horizontal extent. This construction follows \cite[Lemma~A.2]{BLL},
with the planar area estimate obtained from \eqref{eq:section-speed}.
\begin{lemma}[Affine disks in thin domains]\label{lem:initialdisk}
For sufficiently small $\beta>0$, choose
$R\geq\pi c/(2\beta)$ sufficiently large.  If $0\in\Om_0$ and
\[
 \Om_{-1}\cap B_R(0)\subset\{|z|\leq\beta\},
\]
then, after a horizontal translation,
$|g^\pm(0,1)|\leq\beta$ and an affine function
$\ell_0=b_0+v_0\cdot x$, $|v_0|\leq1/2$, lies between the sheets
at $\tau=1$ over a disk of radius
\[
 L_0=\frac{\gamma_n c}{4\beta}.
\]
In the translated coordinates, $0\in D_\tau$ for every $\tau\geq1/2$ for which the flow is defined.
\end{lemma}
\begin{proof}
Take also $R>4\beta$.  Every point of $\Om_{-1}$ with
$|x|\leq R/2$ has $|z|\leq\beta$.  Otherwise its segment to the
origin contains a point with $|z|$ just larger than $\beta$ and
$|x|\leq R/2$, still inside $B_R$, contradicting thinness.  Taking
limits gives the same bound for fiber endpoints wherever defined.

Set $L_*=\pi c/(8\beta)$.  If both horizontal extents of a coordinate
section of $\Om_{-1/2}$ were less than $L_*$, the section would be
compact, with area at most
$2\beta(2L_*)=\pi c/2$.  Its later sections stay compact by nesting
and contain the origin up to time zero.  Their total curvature is
$2\pi$, so \eqref{eq:section-speed} gives area loss at least
$2\pi c$ per unit forward time.  Survival for time $1/2$ requires
initial area at least $\pi c$, a contradiction.  The retained interior
ball about the origin keeps the section transverse throughout the interval.

Reverse coordinate directions so that each positive extent at
$\tau=1/2$ is at least $L_*$.  With $L=L_*/2$, the projection $D_{1/2}$
contains the simplex with vertices $0,Le_1,\ldots,Le_n$.  That
simplex contains the closed ball of radius
\[
 r=\frac{L}{n+\sqrt n}
 \quad\hbox{centered at}\quad x_0=r\sum_{i=1}^n e_i.
\]
Indeed, its distances to the coordinate faces and to the face
$\sum_i x_i=L$ are all $r$.  The simplex, hence this ball, lies in
$B_{R/2}^n(0)$.  By nesting, the ball stays inside $D_\tau$ for
$1/2\leq\tau\leq1$, and the graph values there belong to
$[-\beta,\beta]$.  For a concave or convex function with oscillation
at most $2\beta$ on a ball of radius $r$, the tangent-line inequalities
in opposite directions give gradient norm at the center at most
$2\beta/r$.  Hence
\[
 |Dg^\pm(x_0,\tau)|\leq
 \frac{32\beta^2(n+\sqrt n)}{\pi c}\leq\frac12
\]
provided $\beta^2\leq\pi c/[64(n+\sqrt n)]$.
Apply Lemma~\ref{lem:disk} on $[1/2,1]$ and use
$W(x_0,1)\leq2\beta$.  Its radius is at least
$\gamma_n c/(4\beta)$, and its slope is the upper graph's slope at
$(x_0,1)$.  Translate $x_0$ to the origin.  Nesting retains its
interior projected fiber for every later backward time within the lifetime of the flow.
\end{proof}

A large disk also controls the time needed for vertical displacement.
Following the cone-and-barrier argument of
\cite[Lemma~A.3]{BLL}, we use the strictly convex family
\eqref{eq:comparison-oval} as an inner barrier.
\begin{lemma}[Vertical displacement estimate]\label{lem:vertical}
Suppose the disk of intrinsic radius $R$, centered at $be_z$ in the
plane $z=\ell(x)=b+v\cdot x$, $|v|\leq1$, lies between the sheets
at $\tau_0$.  Put $d_0=g^+(0,\tau_0)-b\geq0$.  If
\[
 0<d=g^+(0,\tau_1)-g^+(0,\tau_0),\qquad
 d_0\leq d\leq R/100,
\]
then
\[
 \tau_1-\tau_0\geq\xi dR,
 \qquad \xi=\frac1{20000\pi nK}.
\]
The analogous statement holds for downward displacement of the lower
sheet.
\end{lemma}
\begin{proof}
Let $p_0=g^+(0,\tau_0)e_z$, $p_1=p_0+de_z$, and
$q=p_0+(d/2)e_z$.  The point $q$ lies outside
$\overline\Om_{-\tau_0}$. The closure of the base disk is in
$\overline\Om_{-\tau_0}\subset\overline\Om_{-\tau_1}$ by nesting.
Since $p_1\in M_{-\tau_1}$, the convex hull of the closed disk and
$p_1$ is a closed cone contained in $\overline\Om_{-\tau_1}$.

Write $\nu_\ell$ for the upward normal to the disk plane and
$\vartheta=\nu_\ell\cdot e_z=(1+|v|^2)^{-1/2}\geq1/\sqrt2$.
The cone height is $(d_0+d)\vartheta$.  Its section in the parallel plane
through $q+s\nu_\ell$, $|s|\leq d/100$, is a disk of radius
\[
 R\frac{(d/2)\vartheta-s}{(d_0+d)\vartheta}
 \geq R\frac{1/2-\sqrt2/100}{2}>R/5.
\]
The center of this section is
$q+(s/\vartheta)e_z$; its tangential displacement from
$q+s\nu_\ell$ has norm $|s||v|\leq d/100$.  The section planes
are strictly between the base and the apex.  Since $d\leq R/100$,
the closed cylinder centered at $q$, of normal half-width $d/100$
and tangential radius $R/100$, lies in the interior of this cone and
hence in $\operatorname{int}\overline\Om_{-\tau_1}=\Om_{-\tau_1}$.

Use orthogonal coordinates $(z,y)\in\R\times\R^n$ centered at
$q$, with the $z$-axis parallel to $\nu_\ell$.  Put
$a=2d/(100\pi)$.  For $u<0$, consider the closed body
\begin{equation}\label{eq:comparison-oval}
 \cos(z/a)\geq e^u\cosh(|y|/a),
 \qquad |z/a|<\pi/2.
\end{equation}
The function $-\log\cos(z/a)+\log\cosh(|y|/a)$ is smooth and
strictly convex, so this is a smooth strictly convex body.  For the
speed calculation set $r=|y|$ and
\[
 S=\sqrt{\tan^2(z/a)+\tanh^2(r/a)}.
\]
On the boundary, the meridional principal curvature and the $n-1$
rotational principal curvatures are
\[
 \kappa=\frac1{aS},\qquad
 \kappa_\theta=\frac{\tanh(r/a)}{rS}
       =\kappa\frac{\tanh(r/a)}{r/a}\leq\kappa.
\]
For the first formula, the numerator in the curvature
of the meridional level curve is
\[
 \sec^2(z/a)\tanh^2(r/a)
 +\operatorname{sech}^2(r/a)\tan^2(z/a)=S^2.
\]
The quotient in the rotational formula tends to one at the smooth
poles $r=0$. Thus $H=\kappa+(n-1)\kappa_\theta\leq n\kappa$, with the
rotational term omitted when $n=1$.

The boundary level function
$\log\cos(z/a)-\log\cosh(r/a)$ has outward derivative $-S/a$.
If $u$ increases in forward time, its inward normal speed is therefore
$a u'/S=a^2u'\kappa$. Choose $u'=2nK/a^2$. The resulting speed
$2nK\kappa$ is at least $2KH$, so the inner barrier comparison in
Section~\ref{subsec:scalar} applies.

At forward time $-\tau_1$ start with
\[
 u=-\log\cosh\frac{R}{100a}.
\]
Its tangential radius is $R/100$ and its normal half-width is less
than $\pi a/2=d/100$, so it is contained in the cylinder just
constructed.  It shrinks to $q$ when $u$ reaches zero, after time
\[
 T=\frac{a^2}{2nK}\log\cosh\frac{R}{100a}
 \geq\frac{aR}{400nK}
 =\frac{dR}{20000\pi nK}.
\]
Here $R/(100a)=\pi R/(2d)\geq50\pi$, and
$\log\cosh x\geq x-\log2\geq x/2$ for such $x$.
If $\tau_1-\tau_0<T$, comparison retains this inner barrier until
$-\tau_0$ while its center $q$ is still an interior point.  This
contradicts $q\notin\overline\Om_{-\tau_0}$.  Reflection in the
horizontal plane proves the lower-sheet statement.
\end{proof}

\subsection{Summable width increments and slab exhaustion}

We retain the dyadic induction of \cite[Section~A.3]{BLL}.
The boundary-flux estimate and the concavity-based gradient bound
also appear in that argument; see especially
\cite[Section~A.3, proof of Claim~A.3.3]{BLL}. We estimate each nonnegative
dyadic width increment using its spatial Lipschitz bound.
\begin{lemma}[Slab exhaustion from local thinness]\label{lem:thin}
There are $\beta>0$ and $R<\infty$, depending only on $n,c,K$, with the
following property. Let $\{\Om_t\}_{t\leq0}$ be a smooth proper embedded
convex ancient flow with inward normal speed $0<cH\leq G\leq KH$.
Suppose that
\[
 0\in\Om_0,\qquad \Om_{-1}\cap B_R(0)\subset\{|z|\leq\beta\}.
\]
Then its past swept domain $\mathcal U=\bigcup_{t\leq0}\Om_t$ is a
finite-width open slab.
\end{lemma}
\begin{proof}
We first estimate the width gained on one time interval.  We then
choose a starting time so that these increments have a small sum, and
use thinness to control the width up to that time.

\smallskip
\noindent\emph{Claim (a single width increment).}
There are constants $h_*\geq2$ and $C<\infty$, depending only on
$n,c,K$, with the following property.  Suppose $h\geq h_*$ and
the double-graph representation above exists for $h/2\leq\tau\leq2h$,
with $0\in D_\tau$ throughout this interval.  Assume
\[
 W(0,h)\leq1,\qquad
 |Dg^\pm(0,\tau)|\leq1\quad(h/2\leq\tau\leq h).
\]
Then
\[
 W(0,2h)-W(0,h)\leq Ch^{-1/(n+1)}.
\]

To prove the claim, put $a=\gamma_n c/2$.  Lemma~\ref{lem:disk},
applied on $[h/2,h]$, supplies an affine graph $\ell$, with
$|D\ell|\leq1$, between the sheets at time $h$ over a horizontal
disk of radius at least
\[
 \frac{\gamma_n c(h/2)}{W(0,h)}\geq ah.
\]
Its image also contains the intrinsic disk of radius $ah$ centered
at $(0,\ell(0))$, as required by Lemma~\ref{lem:vertical}.

We use this disk to obtain a rough bound on the next interval.
Fix $D\geq1$ so that $\xi Da\geq2$, and choose
$h_*\geq\max\{2,100D/a\}$.  The vertical gap from either central
endpoint to the disk center at time $h$ is at most $W(0,h)\leq1$,
and $D\leq ah/100$.  The endpoints are finite, smooth, and monotone
throughout $[h/2,2h]$.  Thus, if either endpoint moves by
$D$ during $[h,2h]$, there is a first such time $\tau$.
Lemma~\ref{lem:vertical} would then give
\[
 \tau-h\geq\xi D(ah)\geq2h,
\]
contrary to $\tau-h\leq h$.  Consequently
\begin{equation}\label{eq:dyadic-rough-width}
 W(0,\tau)\leq M:=1+2D\qquad(h\leq\tau\leq2h).
\end{equation}
Nesting retains the affine disk throughout this interval; in particular,
\[
 B_{ah}^n(0)\subset D_h\subset D_\tau
 \qquad(h\leq\tau\leq2h).
\]

We next improve this rough bound to a decaying increment.  On
$\overline B_{ah/2}^n(0)$, nonnegativity and concavity give
$W(x,\tau)\leq2W(0,\tau)\leq2M$, using the opposite point $-x$.
A nonnegative concave function $u$ on $B_r^n(x)$ satisfies
$|Du(x)|\leq u(x)/r$, by its tangent-line bound in the direction
$-Du(x)$.  Applying this with $r=ah-|x|$ yields
\begin{equation}\label{eq:width-gradient}
 |DW(x,\tau)|\leq\frac{4M}{ah}
 \quad\hbox{on }\overline B_{ah/2}^n(0)\times[h,2h].
\end{equation}
The closed ball lies strictly inside the common projection, so the
graphs are smooth on a neighborhood of this cylinder.  Put
$f(x)=W(x,2h)-W(x,h)\geq0$.  Write $\omega_n$ for the volume of
the unit ball in $\R^n$ and $\partial_r$ for the outward radial
derivative.  Integrating \eqref{eq:widthpde} and using the divergence
theorem gives
\begin{align*}
 \int_{B_{ah/2}^n(0)}f
 &\leq-K\int_h^{2h}\int_{\partial B_{ah/2}^n(0)}
          \partial_r W\,dS\,d\tau\\
 &\leq\frac{4Kn\omega_nM}{a}
       \left(\frac a2\right)^{n-1}h^{n-1}
 =:C_{\mathrm{flux}}h^{n-1},
 \qquad |Df|\leq\frac{8M}{ah}.
\end{align*}

If $d=f(0)>0$, then $d\leq M$ by
\eqref{eq:dyadic-rough-width}.  The Lipschitz bound therefore gives
$f\geq d/2$ on the ball of radius
\[
 r=\frac{adh}{16M}\leq\frac{ah}{16}.
\]
Thus a central increment of size $d$ persists on a ball of radius
proportional to $dh$.  Its contribution to the integral gives
\[
 \frac d2\,\omega_n\left(\frac{adh}{16M}\right)^n
 \leq\int_{B_{ah/2}^n(0)}f\leq C_{\mathrm{flux}}h^{n-1}.
\]
It follows that $d\leq Ch^{-1/(n+1)}$ for a constant depending only
on $n,c,K$; fix such a $C$ from now on.  The case $d=0$ is immediate.
This proves the claim.

\smallskip
\noindent\emph{Choice of the starting time and thinness.}
With $h_*$ and $C$ fixed, choose $T_*\geq h_*$ so large that
\[
 C\sum_{j=0}^{\infty}(2^jT_*)^{-1/(n+1)}
 =\frac{CT_*^{-1/(n+1)}}{1-2^{-1/(n+1)}}\leq\frac14.
\]
Next choose $\beta>0$ small enough for Lemma~\ref{lem:initialdisk}
and so that
\[
 L_0=\frac{\gamma_n c}{4\beta}\geq2,\qquad
 2\beta\leq\frac18\leq\frac{L_0}{100},\qquad
 \frac{\xi L_0}{8}\geq T_*.
\]
These conditions are compatible since $L_0\to\infty$ as
$\beta\downarrow0$.  Finally choose $R$ as in
Lemma~\ref{lem:initialdisk}.  All choices depend only on $n,c,K$,
with $T_*$ fixed before $\beta$ and $R$.

\smallskip
\noindent\emph{Initialization.}
Use the translated coordinates and initial plane
$\ell_0=b_0+v_0\cdot x$ from Lemma~\ref{lem:initialdisk}.
We have $0\in D_\tau$ for every $\tau\geq1/2$.  At $\tau=1$, the
central width is at most
$2\beta$ and the vertical gap from either endpoint to $b_0$ is at
most $2\beta\leq1/8$.  The initial affine graph contains the
intrinsic disk of radius $L_0$.  If either endpoint first moves by
$1/8$ at a time $\tau\in[1,T_*]$, Lemma~\ref{lem:vertical} gives
\[
 \tau-1\geq\frac{\xi L_0}{8}\geq T_*,
\]
contrary to $\tau-1\leq T_*-1$.  Hence
\[
 W(0,\tau)\leq2\beta+\frac14\leq\frac38<\frac12
 \qquad(1\leq\tau\leq T_*).
\]

\smallskip
\noindent\emph{Boundedness of the central fiber.}
Set $h_j=2^jT_*$.  We prove by induction that
\begin{equation}\label{eq:dyadic-width}
 W(0,h_j)\leq\frac12+
 C\sum_{i=0}^{j-1}h_i^{-1/(n+1)}\leq\frac34
 \qquad(j\geq0),
\end{equation}
where the sum is empty for $j=0$.  The initial case follows from
the preceding bound.  Suppose the assertion holds at $j$.
Monotonicity then gives $W(0,\tau)\leq3/4<1$ for
$1\leq\tau\leq h_j$.

The fixed initial disk provides the slope bound needed in the claim.
Indeed, nesting keeps $g^+-\ell_0$ and $\ell_0-g^-$ nonnegative
and concave on $B_{L_0}^n(0)$.  The central gradient estimate used above,
together with $|v_0|\leq1/2$, gives
\[
 |Dg^\pm(0,\tau)|
 \leq|v_0|+\frac{W(0,\tau)}{L_0}
 \leq\frac12+\frac1{L_0}\leq1
 \qquad(1\leq\tau\leq h_j).
\]
Since $h_j\geq h_*$ and $h_j/2\geq1$, the claim applies and yields
\[
 W(0,h_{j+1})-W(0,h_j)\leq Ch_j^{-1/(n+1)}.
\]
Adding this to \eqref{eq:dyadic-width} proves the next induction
step.  Thus the initial disk supplies central slope bounds at every
step, while the new disk at time $h_j$ controls the next increment.

By choosing $h_j\geq\tau$, we obtain $W(0,\tau)\leq3/4$ and
$|Dg^\pm(0,\tau)|\leq1$ for every $\tau\geq1$.  The times $\tau\geq1$
already give the whole past swept domain by nesting.  Its fiber over
$x=0$ is the nested union
\[
 I=(u_-,u_+)=\bigcup_{\tau\geq1}
    \bigl(g^-(0,\tau),g^+(0,\tau)\bigr),
 \qquad 0<u_+-u_-\leq\frac34.
\]

\smallskip
\noindent\emph{Slab exhaustion.}
Apply Lemma~\ref{lem:disk} on $[h_j/2,h_j]$.  At time $h_j$ there is
an affine disk $z=b_j+v_j\cdot x$ between the sheets over $|x|<L_j$,
where
\[
 L_j=\frac{\gamma_n c h_j}{2W(0,h_j)}\longrightarrow\infty,
 \qquad |v_j|\leq1,\qquad
 b_j=\frac{g^+(0,h_j)+g^-(0,h_j)}2\in I.
\]
Pass to a subsequence with $(b_j,v_j)\to(b,v)$.  For each fixed $x$,
the points $(x,b_j+v_j\cdot x)$ belong to $\overline{\mathcal U}$
for all large $j$. Passing to the limit gives
\[
 P=\{(x,b+v\cdot x):x\in\R^n\}\subset\overline{\mathcal U}.
\]
The translation-invariance property in Section~\ref{subsec:recession}
applies to the open convex set $\mathcal U$ and the plane $P$.
Since $(x,z)-(0,z-v\cdot x)=(x,v\cdot x)$ is parallel to $P$, the
description of the central fiber gives
\[
 \mathcal U=\{(x,z):u_-<z-v\cdot x<u_+\}.
\]
This is an open slab of width $(u_+-u_-)/\sqrt{1+|v|^2}$.
\end{proof}
\section{Local speed estimates}\label{sec:curvature}
Lemma~\ref{lem:tso} uses a Tso-type support-function quotient~\cite{Tso} to bound the speed locally from an interior ball. Lemma~\ref{lem:parallel} uses an Ecker--Huisken-type graphical maximum-principle argument~\cite[Section~3]{EH} when the normals stay close to a fixed direction on a past cylinder. For related interior estimates, see \cite[Section~2]{BLL} and \cite[Section~2]{Lynch}. Lemma~\ref{lem:parallel} will turn rigidity of the limiting graphs into speed decay on the approximating flows.

Write
\[
 \Lop=\dot G^{ij}\nabla_i\nabla_j,\qquad
 Q=\dot G^{ij}h_i{}^kh_{kj},\qquad
 \langle\xi,\zeta\rangle_{\dot G}=\dot G^{ij}\xi_i\zeta_j.
\]
Here $\operatorname{tr}\dot G=g_{ij}\dot G^{ij}$. On ambient-vector-valued
functions, $\Lop$ acts componentwise in fixed Euclidean coordinates.
Euler's identity and weighted Cauchy--Schwarz give
\[
 G^2=\bigl(\dot G^{ij}h_{ij}\bigr)^2
 \leq(\operatorname{tr}\dot G)Q
 \leq nKQ.
\]
The mixed shape operator evolves by
\[
 \partial_t h_i{}^j=\nabla_i\nabla^jG+G h_i{}^kh_k{}^j.
\]
Applying $DG$ therefore gives
\begin{equation}\label{eq:qbound}
 (\partial_t-\Lop)G=QG,\qquad Q\geq G^2/(nK).
\end{equation}

We also record the other identities used below. For a fixed ambient point $z$ and unit vector $e$, let
$u=\langle X-z,\nu\rangle$ and $\phi=\langle\nu,e\rangle$. The Weingarten and Codazzi identities, together with homogeneity, imply
\begin{equation}\label{eq:scalaridentities}
 \begin{aligned}
 (\partial_t-\Lop)\nu&=Q\nu,\qquad
 (\partial_t-\Lop)\phi=Q\phi,\qquad (\partial_t-\Lop)u=Qu-2G,\\
 (\partial_t-\Lop)|X-z|^2&=-2\operatorname{tr}\dot G,\\
 (\partial_t-\Lop)|\pi_{e^\perp}X|^2
 &=-2\dot G^{ij}\langle\pi_{e^\perp}\partial_iX,
                          \pi_{e^\perp}\partial_jX\rangle.
 \end{aligned}
\end{equation}
For verification, $\partial_t\nu=\nabla G$ and
$\Lop\nu=\nabla G-Q\nu$. Also, if $V=(X-z)^T$, then
$\nabla_i u=h_{ik}V^k$ and
$\Lop u=\langle\nabla G,V\rangle+G-Qu$, whereas
$u_t=\langle\nabla G,V\rangle-G$.
Finally $\Lop X=-G\nu=\partial_tX$, and applying the product rule to its ambient components proves both distance identities. In particular the last right-hand side is between $-2nK$ and zero.
In the two proofs below, constants denoted by $C$ depend only on
$n,K,\Lambda$ and may change from one estimate to the next.

\begin{lemma}[Speed estimate from an interior ball]\label{lem:tso}
Suppose $B_r(z)\subset\Om_0$ and the flow exists on $[-T,0]$. For $R\geq r$,
\[
 \sup_{\substack{-T/2\leq t\leq0\\X\in M_t\cap B_R(z)}}G
 \leq C(n,K,\Lambda)\left(\frac{R}{r^2}+\frac{R}{r\sqrt T}\right).
\]
\end{lemma}
\begin{proof}
The ball remains inside every earlier domain. Each supporting plane is
therefore at least distance $r$ from $z$, so
$u=\langle X-z,\nu\rangle\geq r$. Set
\[
 q=\frac{G}{u-r/2},\qquad
 \chi=4R^2-|X-z|^2,\qquad F=\sqrt{t+T}\,\chi q.
\]
The denominator is at least $r/2$. Applying the quotient rule to
\eqref{eq:qbound} and \eqref{eq:scalaridentities} gives
\begin{equation}\label{eq:tsoquotient}
 \begin{aligned}
 (\partial_t-\Lop)q
 &=\frac{2}{u-r/2}\langle\nabla q,\nabla u\rangle_{\dot G}
      +2q^2-\frac{rQq}{2(u-r/2)}\\
 &\leq\frac{2}{u-r/2}\langle\nabla q,\nabla u\rangle_{\dot G}
      +2q^2-\frac{r^2}{4nK}q^3.
 \end{aligned}
\end{equation}
Indeed, $Q\geq G^2/(nK)$ implies
\[
 \frac{rQq}{2(u-r/2)}
 \geq\frac{r(u-r/2)}{2nK}q^3
 \geq\frac{r^2}{4nK}q^3.
\]
Thus the shift in the denominator supplies the negative cubic term.
On $|X-z|<2R$, the cutoff and support function satisfy
\[
 (\partial_t-\Lop)\chi\leq2nK,\qquad |\nabla\chi|\leq4R,
 \qquad |\nabla u|\leq2R|A|\leq2R\Lambda G.
\]

Maximize $F$ on $|X-z|\leq2R$, $-T\leq t\leq0$.
This restriction is compact by Lemma~\ref{lem:spacetimeproper}, and $F$
vanishes on its lateral and initial boundaries. At a positive maximum,
$\chi>0$, $t+T>0$, and
\[
 \nabla q=-\frac{q}{\chi}\nabla\chi,\qquad
 0\leq\frac{(\partial_t-\Lop)F}{\sqrt{t+T}}
   =(\partial_t-\Lop)(\chi q)+\frac{\chi q}{2(t+T)}.
\]
The gradient identity and the preceding bounds give
\[
 \begin{aligned}
 \left|\frac{2\chi}{u-r/2}
       \langle\nabla q,\nabla u\rangle_{\dot G}\right|
 &\leq16K\Lambda R^2q^2,\\
 -2\langle\nabla\chi,\nabla q\rangle_{\dot G}
 &\leq32KR^2q/\chi.
 \end{aligned}
\]
Substituting \eqref{eq:tsoquotient} into the product rule therefore yields
\[
 0\leq-\frac{r^2}{4nK}\chi q^3
       +(2\chi+16K\Lambda R^2)q^2
       +2nKq+\frac{32KR^2q}{\chi}
       +\frac{\chi q}{2(t+T)}.
\]
Multiply by $(t+T)\chi/q$ and use
$t+T\leq T$, $\chi\leq4R^2$. In terms of $F$ this gives
\begin{equation}\label{eq:tsomax}
 \frac{r^2}{4nK}F^2
 \leq C R^2\sqrt T F+C R^2T+8R^4.
\end{equation}
Here the time-weight term becomes $\chi^2/2\leq8R^4$.
Solving the quadratic inequality bounds the maximum by
\[
 \max F\leq C\left(\frac{R^2\sqrt T}{r^2}
       +\frac{R\sqrt T}{r}+\frac{R^2}{r}\right)
 \leq C\left(\frac{R^2\sqrt T}{r^2}+\frac{R^2}{r}\right),
\]
where $R\geq r$ absorbs the middle term. On the region in the
statement, $\chi\geq3R^2$, $t+T\geq T/2$, and $u-r/2\leq R$.
Hence
\[
 G=\frac{(u-r/2)F}{\sqrt{t+T}\,\chi}
 \leq C\left(\frac{R}{r^2}+\frac{R}{r\sqrt T}\right).
\]
\end{proof}

\begin{lemma}[Speed estimate for almost parallel normals]\label{lem:parallel}
Suppose a patch is an upper graph over $B_R^n\subset e^\perp$ throughout $[-T,0]$, and
\[
 1-\varepsilon\leq\phi=\langle\nu,e\rangle\leq1,
 \qquad0<\varepsilon\leq\tfrac14.
\]
Then on its inner half-disk and times $[-T/2,0]$,
\begin{equation}\label{eq:parallel}
 G\leq C(n,K,\Lambda)\sqrt\varepsilon
       \left(R^{-1}+T^{-1/2}\right).
\end{equation}
\end{lemma}
\begin{proof}
For the maximum argument, restrict to the closed graph over
$\overline B_{3R/4}^n\times[-T,0]$. This cylinder lies strictly
inside the original graph domain and is smooth and compact. Set
\[
 q=\frac{G}{\phi-1+2\varepsilon},\qquad
 \chi=\frac{9R^2}{16}-|\pi_{e^\perp}X|^2,\qquad
 F=\sqrt{t+T}\,\chi q.
\]
The denominator lies in $[\varepsilon,2\varepsilon]$, and
$1-2\varepsilon\geq1/2$. The quotient rule gives
\[
 \begin{aligned}
 (\partial_t-\Lop)q
 &=\frac{2}{\phi-1+2\varepsilon}
       \langle\nabla q,\nabla\phi\rangle_{\dot G}
       -\frac{(1-2\varepsilon)Qq}{\phi-1+2\varepsilon}\\
 &\leq\frac{2}{\phi-1+2\varepsilon}
       \langle\nabla q,\nabla\phi\rangle_{\dot G}
       -\frac{\varepsilon}{2nK}q^3.
 \end{aligned}
\]
The cubic term follows from
\[
 \frac{(1-2\varepsilon)Qq}{\phi-1+2\varepsilon}
 \geq\frac{(1-2\varepsilon)(\phi-1+2\varepsilon)}{nK}q^3
 \geq\frac{\varepsilon}{2nK}q^3.
\]
Almost parallel normals also make the drift small:
$|e^T|^2=1-\phi^2\leq2\varepsilon$, so
\[
 |\nabla\phi|=|A(e^T)|\leq\Lambda G\sqrt{2\varepsilon}.
\]
By \eqref{eq:scalaridentities},
$(\partial_t-\Lop)\chi\leq2nK$ and $|\nabla\chi|\leq2R$.

The function $F$ vanishes on the lateral and initial boundaries of
the restricted cylinder. At a positive maximum, as in the preceding
proof,
\[
 \nabla q=-\frac{q}{\chi}\nabla\chi,\qquad
 0\leq(\partial_t-\Lop)(\chi q)+\frac{\chi q}{2(t+T)}.
\]
The tangential derivative of $F$ arising from fixed graph
coordinates vanishes at its spatial maximum. There the drift and
cutoff terms satisfy
\[
 \begin{aligned}
 \left|\frac{2\chi}{\phi-1+2\varepsilon}
       \langle\nabla q,\nabla\phi\rangle_{\dot G}\right|
 &\leq4K\Lambda R\sqrt{2\varepsilon}\,q^2,\\
 -2\langle\nabla\chi,\nabla q\rangle_{\dot G}
 &\leq8KR^2q/\chi.
 \end{aligned}
\]
The product rule consequently gives
\[
 0\leq-\frac{\varepsilon}{2nK}\chi q^3
       +4K\Lambda R\sqrt{2\varepsilon}\,q^2
       +2nKq+\frac{8KR^2q}{\chi}
       +\frac{\chi q}{2(t+T)}.
\]
Multiplying by $(t+T)\chi/q$, and using
$t+T\leq T$ and $\chi\leq R^2$, yields
\[
 \frac{\varepsilon}{2nK}F^2
 \leq4K\Lambda R\sqrt{2\varepsilon T}\,F
       +(2n+8)KR^2T+\frac{R^4}{2}.
\]
Solving this quadratic gives
\[
 \max F\leq\frac{C}{\sqrt\varepsilon}(R\sqrt T+R^2).
\]
On the inner half-disk, $\chi\geq5R^2/16$, and on the later half
of the interval, $t+T\geq T/2$. Therefore
\[
 G=\frac{(\phi-1+2\varepsilon)F}{\sqrt{t+T}\,\chi}
 \leq C\sqrt\varepsilon\left(R^{-1}+T^{-1/2}\right).
\]
This proves \eqref{eq:parallel}.
\end{proof}

In particular, for a sequence of upper graphs over a fixed cylinder
$B_R^n\times[-T,0]$ with common bounds $K,\Lambda$, uniform convergence
of the normals to $e$ implies uniform convergence of the speeds to zero
on $B_{R/2}^n\times[-T/2,0]$. Apply \eqref{eq:parallel} with
$\varepsilon_i=i^{-1}+\sup_{B_R^n\times[-T,0]}(1-\nu_i\cdot e)$
for all sufficiently large $i$.

\section{Graph compactness and height rigidity}\label{sec:compactness}
The local speed estimates and the bound $|A|\leq\Lambda G$ yield spatial $C^1$ compactness of boundary graphs. Spatial $C^1$ convergence of graphs means that $u_i\to u$ and $D_xu_i\to D_xu$ locally uniformly in space-time in fixed graph coordinates. The limiting heights satisfy two uniformly parabolic scalar inequalities, which yield supporting-plane rigidity up to the terminal time. This rigidity forces speed decay at a marked point of contact.

We use one compactness statement for a \emph{marked} sheet and another, under a common interior-ball condition, for the whole boundary.

\subsection{Persistence and compactness of a marked sheet}
\begin{lemma}[Marked-sheet persistence]\label{lem:marked}
Suppose $p\in M_0$ and
\[
 G\leq S,\qquad |A|\leq L
 \quad\text{on }M_t\cap B_\rho(p),\quad -T\leq t\leq0,
\]
where $\rho,T,S,L>0$. Put $e=\nu(p,0)$ and translate $p$ to the origin. There are $a>0$ and $0<\delta\leq T$, depending only on $n,\rho,T,S,L$, such that the sheet through the marked terminal point is an upper graph
\[
 x+u(x,t)e,\qquad (x,t)\in B_{2a}^n\times[-\delta,0],
 \quad B_{2a}^n\subset e^\perp,
\]
with $u(0,0)=0$, $Du(0,0)=0$, and
\begin{equation}\label{eq:markedbounds}
 |Du|\leq1,\qquad |D^2u|\leq2\sqrt2 L,\qquad |u_t|\leq\sqrt2 S.
\end{equation}
These bounds concern only the marked sheet.

For a sequence with the same bounds, rotate the terminal normals to a fixed direction. A subsequence of the marked graphs converges in spatial $C^1$ on smaller closed cylinders. The limiting graph is spatially $C^{1,1}$ and Lipschitz in time, and its gradient is locally $1/2$-H\"older continuous in time.
\end{lemma}
\begin{proof}
\emph{Constructing the terminal disk.}
Choose $a$ sufficiently small that $a\ll\rho$ and $aL\ll1$, with dimensional constants fixed below. At time zero the inverse function theorem first gives a graph near the origin. Continue this graph along straight projected segments of length at most $8a$. While its slope is at most $1/10$, a lifted segment has length at most twice its projected length. The Weingarten equation therefore bounds the change of its unit normal by $16La$. Choosing $aL$ small enough makes this smaller than half the change required to reach slope $1/10$ from slope zero. Thus a first loss of the slope bound is impossible. The height and length estimates also keep the lift strictly inside $B_\rho$.

A lift cannot stop at an interior projected point: properness gives a limiting point in the controlled ambient ball, and the angle bound permits a further local graph there. The outward normal has positive $e$-component, so convexity identifies this graph with the upper endpoint of its vertical fiber. In particular, different continuations cannot give different upper sheets. We obtain a terminal graph on a neighborhood of $\overline B_{8a}^n$, with slope at most $1/10$. The graph formula \eqref{eq:graphgeometry} gives a Hessian bound $C_nL$, and integration from $u(0,0)=Du(0,0)=0$ gives
\[
 |u(x,0)|\leq C_nLa^2\qquad(|x|\leq8a).
\]

\emph{Controlling the transported disk.}
Transport this closed disk backwards by its material trajectories under $\partial_tX=-G\nu$. Choose $\delta\leq T$ so that $S\delta\ll a$. Every transported point stays inside $B_\rho$: until a proposed first exit its displacement is at most $S\delta$, smaller than the terminal disk's margin to $\partial B_\rho$. Denote the transported disk at time $t$ by $\mathcal D_t$. It lies in the tube
\[
 |\langle X,e\rangle|\leq C_nLa^2+S\delta=:b,
\]
and the projection of $\partial\mathcal D_t$ onto $e^\perp$ stays outside $B_{7a}^n$. Decrease $aL$ and $S\delta/a$ so that
\[
 2b<a/4,\qquad La<1/2.
\]
These choices depend only on the constants in the statement.

We next show that vertical projection has no critical point on the part of $\mathcal D_t$ projecting into $\overline B_{4a}^n$. At any such point, suppose that the tangential component $e^T$ of $e$ has length at least $1/2$. Start a unit-speed intrinsic geodesic $\gamma$ with initial tangent $e^T/|e^T|$. It cannot reach $\partial\mathcal D_t$ in length $a$: its projected displacement is at most its length, whereas the projected boundary is at least $3a$ away. The compactness and smoothness of $\mathcal D_t$ guarantee geodesic continuation up to that length. Its ambient acceleration satisfies
\[
 D_{\dot\gamma}\dot\gamma
 =-h(\dot\gamma,\dot\gamma)\nu,\qquad
 |D_{\dot\gamma}\dot\gamma|\leq L.
\]
Hence its vertical displacement after length $a$ is at least
\[
 a|e^T|-\frac{La^2}{2}\geq\frac a2-\frac{La^2}{2}>\frac a4.
\]
This contradicts the tube's total thickness $2b<a/4$. Consequently
\[
 |e^T|<1/2,\qquad |\nu\cdot e|>\sqrt3/2
\]
at every point under consideration.

\emph{Counting sheets.}
Parametrize $\mathcal D_t$ by the original closed disk and consider the map
\[
 (q,t)\longmapsto\bigl(\pi_{e^\perp}X(q,t),t\bigr).
\]
Over $B_{4a}^n\times[-\delta,0]$ its spatial Jacobian is nonsingular. It is proper over compact subsets of this target, because the parameter disk is compact and its lateral boundary projects outside $B_{7a}^n$. Each target point therefore has finitely many preimages. The inverse function theorem continues each preimage uniquely to nearby space-time points; compactness prevents additional preimages from appearing without a limiting preimage. Thus the number of preimages is locally constant, also at the one-sided time endpoints. The target cylinder is connected and that number equals one at time zero. It equals one everywhere.

On the resulting graph, $\nu\cdot e$ is continuous on the connected cylinder, has absolute value greater than $\sqrt3/2$, and is positive at time zero. Hence $\nu\cdot e>\sqrt3/2$ throughout. Restricting to $B_{2a}^n$ leaves a spatial margin for subsequent estimates. For an upper graph, with $v=(1+|Du|^2)^{1/2}$, its induced metric and second fundamental form are
\[
 g_{ij}=\delta_{ij}+u_i u_j,\qquad h_{ij}=-u_{ij}/v,
 \qquad u_t=-vG.
\]
Therefore $|Du|\leq1$, $|D^2u|\leq(1+|Du|^2)^{3/2}|A|\leq2\sqrt2 L$, and $|u_t|\leq\sqrt2 S$, proving \eqref{eq:markedbounds}.

\emph{Compactness up to the last slice.}
The height bounds give equicontinuity in space and time. To obtain equicontinuity of the gradients in time, compare a spatial derivative with its difference quotient at step $h_0$ inside a smaller disk. The Hessian and time-derivative bounds give, component by component,
\[
 |D_j u(x,t)-D_j u(x,s)|
 \leq C h_0+C|t-s|/h_0.
\]
Taking $h_0$ comparable to $|t-s|^{1/2}$, and using the gradient bound when this step would exceed the available spatial margin, yields
\begin{equation}\label{eq:gradienttime}
 |Du(x,t)-Du(x,s)|\leq C|t-s|^{1/2}
\end{equation}
on smaller closed cylinders. Arzel\`a--Ascoli applies simultaneously to $u$ and $Du$. The fundamental theorem of calculus along spatial segments identifies the limit of $Du$ as the gradient of the limiting height. The uniform Hessian and time bounds pass to spatial $C^{1,1}$ and temporal Lipschitz bounds. All these estimates hold at $t=0$, so the convergence includes the terminal slice.
\end{proof}

\subsection{Compactness in the presence of a common interior ball}
\begin{lemma}[Compactness under a common interior-ball condition]\label{lem:commoncompact}
Let a sequence of convex flows with admissible cones and speeds $(\Gamma_i,G_i)$ be defined on $[a_0-\theta,b_0]$, where $\theta>0$. Assume the two pointwise bounds in \eqref{eq:assumptions} hold with the same $K,\Lambda$ for every $i$. Suppose
\[
 B_r(z)\subset\Om^i_{b_0}\qquad\text{for every }i.
\]
After passage to a subsequence, $\overline\Om^i_t$ converges locally in Hausdorff distance, locally uniformly in $t\in[a_0,b_0]$, to a nested family of closed convex sets $C_t$ with $B_r(z)\subset\operatorname{int}C_t$.

At every $q\in\partial C_{t_*}$, including either time endpoint, there are fixed local upper-graph charts in the direction $(q-z)/|q-z|$. The approximating graphs have uniform bounds on their spatial Hessians and time derivatives, and for all sufficiently large $i$ they contain every point of $M_t^i\cap B_a(q)$ for some fixed $a>0$ and every time in the chart. The graphs converge in spatial $C^1$ on smaller closed space-time cylinders restricted to $[a_0,b_0]$. The limiting boundary graphs are concave, spatially $C^{1,1}$, and locally Lipschitz in time. Their spatial gradients satisfy \eqref{eq:gradienttime}. The sets and their boundary charts are locally continuous in time. The limiting sets $C_t$ are allowed to equal $\R^{n+1}$.
\end{lemma}
\begin{proof}
\emph{Uniform bounds on bounded ambient regions.}
Nesting retains $B_r(z)$ at every earlier time. For each $t\in[a_0,b_0]$, apply Lemma~\ref{lem:tso} on $[t-\theta,t]$. Its constants are independent of $i$ and $t$. Thus, on $B_R(z)\times[a_0,b_0]$, the speeds have a common bound $S_R$ and $|A|\leq\Lambda S_R$. The time buffer $\theta$ gives this bound uniformly for $t\in[a_0,b_0]$.

\emph{Compactness of the closed sets, uniformly in time.}
Set
\[
 d_i(x,t)=\operatorname{dist}(x,\overline\Om^i_t).
\]
These functions are spatially $1$-Lipschitz, vanish at $z$, and are nondecreasing in time. Fix $|x-z|\leq R$. If $x$ is exterior at time $s$, its nearest point $q\in\partial\Om^i_s$ satisfies
\[
 |q-z|\leq |q-x|+|x-z|=d_i(x,s)+|x-z|\leq2R,
\]
because $z\in\overline\Om^i_s$. Transporting $q$ to a nearby later time $t$ keeps it inside $B_{3R}(z)$, by the speed bound and a first-exit argument. Hence
\[
 0\leq d_i(x,t)-d_i(x,s)\leq S_{3R}(t-s)
\]
for a time increment bounded in terms of $R$ and $S_{3R}$. If $x$ initially belongs to the domain and is exterior later, begin the same argument at its first boundary crossing; before that crossing the distance is zero. Smooth local boundary charts and Lemma~\ref{lem:spacetimeproper} justify this first crossing. Subdivision gives a common temporal Lipschitz bound on the whole interval.

A diagonal Arzel\`a--Ascoli selection makes $d_i$ converge locally uniformly in $(x,t)$ to a function $d$. The distance-function argument in Lemma~\ref{lem:convexcompact} identifies $d(\cdot,t)$ with the distance to a nonempty closed convex set $C_t$. Nesting passes to the limit, and $B_r(z)\subset C_t$ implies $B_r(z)\subset\operatorname{int}C_t$. Thus the convergence is the asserted local Hausdorff convergence, uniformly in time.

\emph{Uniform charts and exclusion of an extra nearby sheet.}
Fix $q\in\partial C_{t_*}$. The common ball gives $R_*:=|q-z|\geq r$; put $e=(q-z)/R_*$. At every boundary point $y$ of every approximating domain, its supporting-plane inequality is
\[
 \nu_i(y,t)\cdot(y-z)\geq r.
\]
Consequently, whenever $|y-q|<r/2$,
\begin{equation}\label{eq:commonangle}
 \nu_i(y,t)\cdot e
 =\frac{\nu_i(y,t)\cdot(y-z)+\nu_i(y,t)\cdot(q-y)}{R_*}
 \geq\frac{r}{2R_*}>0.
\end{equation}
This inequality holds at all times in the interval and for \emph{all} boundary points in the indicated neighborhood. Each line parallel to $e$ has at most one boundary endpoint with positive outward $e$-component, so all these points belong to the same upper sheet.

Lemma~\ref{lem:convexcompact} gives $q_i\in\partial\Om^i_{t_*}$ converging to $q$. Transport $q_i$ a short time in either available time direction. The local speed bound keeps these transported points close to $q$, including when $t_*$ is an endpoint of $[a_0,b_0]$. At each such time, \eqref{eq:commonangle} first gives a local graph. Continue it along projected segments as in the proof of Lemma~\ref{lem:marked}. The uniform angle bounds its slope, so a sufficiently small fixed projected segment stays in $B_{r/2}(q)$. Properness prevents an interior end of the continuation, and uniqueness of the upper fiber endpoint makes the continuation single valued. For a sufficiently short time interval and all sufficiently large $i$, this yields graphs over a fixed disk of radius $b>0$ centered at $q$ in $q+e^\perp$. Choose $0<a<\min\{b,r/2\}$. Every boundary point in $B_a(q)$ projects into this disk and is an upper endpoint by \eqref{eq:commonangle}, so it belongs to the graph at its time.

On this cylinder the angle bound, curvature bound, and identity $u_t=-G/(\nu\cdot e)$ give uniform bounds for $Du$, $D^2u$, and $u_t$. The interpolation argument \eqref{eq:gradienttime} gives uniform temporal continuity of $Du$.

Choose at each point of the limiting space-time boundary a relatively open space-time neighborhood in $\R^{n+1}\times[a_0,b_0]$ covered by one of these charts with a spatial and relative time margin. These neighborhoods admit a countable subcover by second countability. Extract a diagonal subsequence along which the heights and spatial gradients converge uniformly on smaller closed cylinders containing the projections of the selected neighborhoods to the corresponding graph bases and time intervals. At each time of such a cylinder the limiting graph lies in $\partial C_t$ by Lemma~\ref{lem:convexcompact}. Conversely, that lemma approximates each nearby point of $\partial C_t$ by points of $M_t^i$. The coverage of the approximating charts puts these points on the corresponding graphs, so the limits represent the local boundary of $C_t$ and agree geometrically on overlaps.

For an arbitrary $(q,t_*)$ on the limiting boundary, restrict a selected chart containing it. Inequality \eqref{eq:commonangle}, now with center $q$, gives transversality to the prescribed direction $(q-z)/|q-z|$ for the limiting and approximating graphs near this point. The spatial inverse function theorem and the uniform spatial $C^1$ convergence give graphs in that direction over a common smaller disk on a relative time interval about $t_*$. Restriction and regraphing preserve the bounds and the coverage after shrinking the neighborhood. The uniform time estimates prove boundary continuity up to both endpoints, and concavity follows from convexity of the enclosed sets.
\end{proof}

\subsection{Height inequalities and rigidity at the terminal slice}
\begin{lemma}[Stability of the height inequalities]\label{lem:height}
Every upper graph from either compactness lemma satisfies, in the viscosity sense on the open time interval,
\begin{equation}\label{eq:height}
 K P(Du):D^2u\leq u_t\leq c P(Du):D^2u.
\end{equation}
Here $P$ is the inverse graph metric defined in \eqref{eq:graphprojection}. If $|Du|\leq M$, both scalar operators are uniformly parabolic, with constants depending only on $c,K,M$.
\end{lemma}
\begin{proof}
For a smooth upper boundary graph the outward normal points upwards, $D^2u\leq0$, and
\[
 H=-\frac{P(Du):D^2u}{(1+|Du|^2)^{1/2}},\qquad
 u_t=-(1+|Du|^2)^{1/2}G.
\]
Here $H>0$, because $G>0$ and $G\leq KH$. Therefore
\[
 u_t=(G/H)P(Du):D^2u.
\]
By \eqref{eq:ell}, the ratio $G/H$ lies in $[c,K]$. Multiplying by the nonpositive quantity $P(Du):D^2u$ gives \eqref{eq:height}. Both scalar operators are common to all the approximating graphs because $c=1/(\sqrt n\Lambda)$ and $K$ are fixed.

Both scalar operators are defined for arbitrary symmetric test Hessians. For the upper inequality, whenever a $C^{2,1}$ function $\phi$ touches $u$ from above at an interior space-time point, one requires
\[
 \phi_t-cP(D\phi):D^2\phi\leq0.
\]
The lower inequality is tested by functions touching from below and requires
\[
 \phi_t-KP(D\phi):D^2\phi\geq0.
\]
These are respectively the viscosity subsolution and supersolution conditions.

For an upper test at $(x_0,t_0)$, make the contact strict on a small closed space-time neighborhood by adding to $\phi$ a small positive multiple of $|x-x_0|^4+(t-t_0)^2$. This does not change its relevant derivatives at the contact. Local uniform convergence of $u_i$ to $u$ implies that maximum points of $u_i-\phi$ lie in the interior of this neighborhood and converge to $(x_0,t_0)$. Adding a constant to $\phi$ makes it an upper test for $u_i$ at such a maximum. Apply the smooth inequality and pass to the limit, using continuity of $(p,X,s)\mapsto s-cP(p):X$. Lower tests are handled by subtracting the same strictness perturbation and using minima. Removing the perturbation proves both assertions.

The inverse graph metric satisfies
\[
 (1+M^2)^{-1}I\leq P(Du)\leq I.
\]
Thus the two diffusion matrices $cP(Du)$ and $KP(Du)$ have eigenvalues uniformly bounded above and away from zero on the chart.

For a boundary that is spatially $C^1$, these conditions are independent of the choice of transverse upper-graph direction. A test graph in a new direction has the same outward normal as the boundary at contact. Its local defining function, positive above the test, increases in both upward directions near contact. The test can therefore be written as a graph in the original direction with the same contact type. The upper and lower test inequalities are respectively $V\geq cH$ and $V\leq KH$, where $V$ is the inward normal velocity and $H$ the mean curvature of the test hypersurface with this outward normal. These quantities are independent of the graph direction.
\end{proof}

\begin{lemma}[Affine-contact rigidity]\label{lem:terminalrigidity}
Let $U\subset\R^n$ be open and connected, and let $u,Du$ be continuous on $U\times(a_0,b_0]$, with locally bounded $Du$. Suppose \eqref{eq:height} holds on $U\times(a_0,b_0)$. Let $\ell$ be affine.
\begin{enumerate}
\item If $u\leq\ell$ throughout this cylinder and $u(x_0,b_0)=\ell(x_0)$ at some $x_0\in U$, then $u=\ell$ on $U\times(a_0,b_0]$.
\item If $u\geq\ell$ throughout this cylinder and $u(x_0,b_0)=\ell(x_0)$ at some $x_0\in U$, the same conclusion holds.
\end{enumerate}
\end{lemma}
\begin{proof}
\emph{Reducing both cases to positivity propagation.}
In the first case set $w=\ell-u\geq0$; in the second set $w=u-\ell\geq0$. The viscosity test definition gives, respectively,
\[
 w_t-cP(Du):D^2w\geq0,\qquad
 w_t-KP(Du):D^2w\geq0.
\]
For example, a lower test $\psi$ for $\ell-u$ gives the upper test $\ell-\psi$ for $u$. At the contact, $D(\ell-\psi)=Du$ since $u$ is spatially $C^1$. This verifies the first displayed inequality with the coefficient evaluated at $Du$. Write either diffusion matrix as $a(x,t)$. It is continuous and satisfies
\[
 \lambda I\leq a(x,t)\leq\Lambda_0 I
\]
on each compact subcylinder, for positive constants $\lambda,\Lambda_0$.

It suffices to show that positivity at an earlier point propagates to $(x_0,b_0)$. Suppose $w(y,s)>0$ for some $a_0<s<b_0$. Choose a smooth path $\gamma:[s,b_0]\to U$ joining $y$ to $x_0$. Its image is compact. Choose $R>0$ so small that its closed $R$-tube lies in a bounded open set $D\Subset U$ and that $w(\cdot,s)$ is bounded below by a positive number on $\overline B_R^n(y)$.

\emph{A subsolution carried along the path.}
Use the smooth compactly supported bump
\[
 \varphi(\xi)=
 \begin{cases}
 \exp\bigl(-1/(R^2-|\xi|^2)\bigr),&|\xi|<R,\\
 0,&|\xi|\geq R.
 \end{cases}
\]
We claim that, for a finite constant $C$ depending on the path, $R$, and the ellipticity bounds,
\[
 z(x,t)=\varepsilon e^{-C(t-s)}\varphi(x-\gamma(t))
 \quad\text{satisfies}\quad z_t-a:D^2z\leq0.
\]
Put $\xi=x-\gamma(t)$ and $d=R^2-|\xi|^2$ inside the support. Direct differentiation gives
\[
 \frac{D^2\varphi}{\varphi}
 =-\frac{2I}{d^2}
   +\left(\frac4{d^4}-\frac8{d^3}\right)\xi\otimes\xi,
\]
and hence
\[
 \frac{\partial_t\varphi(x-\gamma(t))-a:D^2\varphi(x-\gamma(t))}
      {\varphi(x-\gamma(t))}
 =\frac{2\gamma'(t)\cdot\xi+2\operatorname{tr}a}{d^2}
   +\left(\frac8{d^3}-\frac4{d^4}\right)\xi^Ta\xi.
\]
As $d\downarrow0$, the negative term of order $d^{-4}$ dominates uniformly: there $|\xi|\geq R/2$ and $\xi^Ta\xi\geq\lambda R^2/4$. Away from the support boundary all denominators are bounded away from zero. The displayed expression therefore has a finite uniform upper bound. Choose $C$ above this bound. Outside the support all derivatives of the bump vanish, so the claimed subsolution inequality holds everywhere on $D\times[s,b_0]$. Taking $\varepsilon>0$ small gives $z(\cdot,s)\leq w(\cdot,s)$; on the lateral boundary $z=0\leq w$.

\emph{Comparison and the last time.}
For $s<T<b_0$ and $\kappa>0$, the smooth function
\[
 z_\kappa(x,t)=z(x,t)-\frac{\kappa}{T-t}
\]
is a strict subsolution on $D\times(s,T)$. It lies below $w$ initially and on the lateral boundary and tends to $-\infty$ as $t\uparrow T$. If $z_\kappa-w$ had a positive maximum, it would occur at an interior point. Subtracting that maximum from $z_\kappa$ would provide a lower test for $w$ there with
\[
 (z_\kappa)_t-a:D^2z_\kappa
 \leq-\frac{\kappa}{(T-t)^2}<0,
\]
contradicting the supersolution condition. Thus $z_\kappa\leq w$. Let $\kappa\downarrow0$, then allow $T\uparrow b_0$. Continuity at the terminal slice yields
\[
 w(x_0,b_0)\geq z(x_0,b_0)
 =\varepsilon e^{-C(b_0-s)}e^{-1/R^2}>0,
\]
a contradiction. Hence $w$ cannot be positive at any earlier point. Positivity at a point of the terminal slice would imply earlier positivity by continuity, and is excluded as well. This proves both assertions.
\end{proof}

\subsection{Global supporting-plane rigidity}
The next proposition extends local affine-contact rigidity to a classification by stationary halfspaces and slabs.

\begin{proposition}[Supporting-plane rigidity]\label{prop:globalrigidity}
Let $a_0<b_0$, and let $\{C_t:a_0\leq t\leq b_0\}$ be a nested family of closed convex sets with nonempty interior and $C_t\ne\R^{n+1}$, locally continuous in time as sets and boundary charts. Assume their boundaries have the local upper-graph regularity in Lemma~\ref{lem:commoncompact}, and that the graphs satisfy \eqref{eq:height}. Suppose a fixed supporting plane $P_0$ of $C_{a_0}$ contains a point $p$ belonging to every $C_t$. Then
\[
 C_t=C_{a_0}\qquad(a_0\leq t\leq b_0),
\]
and this stationary set is a halfspace or a slab bounded by planes parallel to $P_0$.
\end{proposition}
\begin{proof}
\emph{From one contact point to a whole plane.}
Fix $t\in(a_0,b_0]$ and set $S_t=C_t\cap P_0$. This set contains $p$ and is relatively closed in $P_0$. By nesting, every $C_s$ with $a_0\leq s\leq t$ lies in the closed halfspace bounded by $P_0$ that contains $C_{a_0}$.

To show that $S_t$ is relatively open, take $q\in S_t$. The plane $P_0$ supports $C_t$ at $q$, so the $C^1$ boundary has tangent plane $P_0$ at $q$. The local boundary chart can therefore be written as an upper graph over a disk in $P_0$ on a short preceding time interval. Its upward direction points out of the supporting halfspace. By the regraphing argument in Lemma~\ref{lem:height}, its height satisfies \eqref{eq:height}. The halfspace condition gives $u\leq0$, and $u(q,t)=0$. Lemma~\ref{lem:terminalrigidity}(1) yields $u=0$ on the chart up to time $t$, so $S_t$ contains a neighborhood of $q$ in $P_0$. Since $P_0$ is connected, $S_t=P_0$.

\emph{The resulting convex set is a halfspace or a slab.}
By Section~\ref{subsec:recession}, each $C_t$ containing $P_0$ is invariant under translations parallel to $P_0$. Translate the plane through the origin and choose a unit normal $e$ so that $C_t\subset\{x\cdot e\leq0\}$. Then, for each $a_0<t\leq b_0$,
\[
 C_t=\{x+se:x\in P_0,\ s_-(t)\leq s\leq0\},
 \qquad -\infty\leq s_-(t)<0,
\]
with the evident interpretation when $s_-(t)=-\infty$.

\emph{Stationarity and the time endpoints.}
The function $s_-$ is nondecreasing by nesting. Wherever it is finite, boundary-chart continuity supplies the lower boundary plane on a neighborhood in time, also one-sidedly at $b_0$. After reversing $e$, its upper-graph height is the spatially constant function $h(t)=-s_-(t)$ and satisfies \eqref{eq:height} by the same regraphing argument. Testing with functions of time alone gives $h'=0$ in the viscosity sense. One-dimensional comparison with constants gives local constancy, which extends to $b_0$ by continuity.

The set of times with $s_-(t)>-\infty$ is a terminal interval, since $s_-$ is nondecreasing. Boundary-chart continuity makes it relatively open, and the preceding argument makes $s_-$ constant, say equal to $A$, on this interval. It cannot start at an interior time $t_c>a_0$. Before $t_c$ the set would be the halfspace $\{x\cdot e\leq0\}$, whereas immediately after $t_c$ it would be the slab $\{A\leq x\cdot e\leq0\}$. The distance of the fixed point $(A-1)e$ to these sets is respectively zero and one, contradicting local continuity of the distance functions at $t_c$. The same continuity argument applies at $b_0$.

Consequently all slices in $(a_0,b_0]$ are the same halfspace, or all are the same slab. Local Hausdorff continuity at $a_0$ identifies $C_{a_0}$ with that same set. Thus the family is stationary on $[a_0,b_0]$.
\end{proof}

\begin{corollary}[Speed decay under supporting-plane contact]\label{cor:speeddecay}
Let $\{\Om^i_t\}$ be a sequence of convex ancient flows with admissible cones and speeds $(\Gamma_i,G_i)$ satisfying \eqref{eq:assumptions} with the same $K,\Lambda$. Suppose $0\in M^i_0$ and that $\overline\Om^i_{-1}\to C$ locally in the Hausdorff sense, where $\operatorname{int}C\ne\varnothing$ and $0\in\partial C$. Then
\[
 G_i(0,0)\longrightarrow0.
\]
\end{corollary}
\begin{proof}
Suppose that the conclusion fails. Pass to a subsequence along which $G_i(0,0)\geq\varepsilon_0>0$. By nesting, zero belongs to $\overline\Om^i_t$ at every $t\leq0$. Choose a unit normal $e$ to a supporting plane of $C$ through zero with $C\subset\{x:x\cdot e\leq0\}$.

\emph{Stationarity of the limiting domains.}
Choose $z$ and $r>0$ with $\overline B_{4r}(z)\subset\operatorname{int}C$. Fix
\[
 \Delta=\min\{1/4,r^2/(nK)\},\qquad
 N=\lceil1/\Delta\rceil,\qquad
 t_j=\min\{-1+j\Delta,0\}\quad(0\leq j\leq N).
\]
By Lemma~\ref{lem:convexcompact}, $\overline B_{3r}(z)\subset\Om^i_{-1}$ for all sufficiently large $i$. Suppose on the current subsequence that $\overline\Om^i_{t_j}\to C$ and $\overline B_{3r}(z)\subset\Om^i_{t_j}$, with $j<N$. The comparison sphere in \eqref{eq:spheres} has squared radius $9r^2-4nKh\geq5r^2$ after time $0\leq h\leq\Delta$. Hence $B_{2r}(z)\subset\Om^i_{t_{j+1}}$.

Apply Lemma~\ref{lem:commoncompact} on $[t_j,t_{j+1}]$ with time buffer $\theta=\Delta$. After a further subsequence the limiting domains $C_t$ have nonempty interior and their boundary graphs satisfy \eqref{eq:height} by Lemma~\ref{lem:height}. The left endpoint limit is $C$ and
\[
 0\in C_t\subset C\subset\{x:x\cdot e\leq0\}
 \qquad(t_j\leq t\leq t_{j+1}).
\]
Proposition~\ref{prop:globalrigidity} gives $C_t=C$ throughout the interval, with $e^\perp$ a boundary plane. Interior persistence at $t_{j+1}$ restores $\overline B_{3r}(z)\subset\Om^i_{t_{j+1}}$ for all sufficiently large $i$. The same step size therefore applies at each stage, and finitely many extractions reach time zero.

\emph{Vanishing speed.}
On the final interval $[t_{N-1},0]$ the limiting boundary near zero is the stationary plane $e^\perp$. This plane is transverse to the original chart direction $-z/|z|$ since $z\cdot e<0$. Orthogonal projection onto $e^\perp$ is a linear isomorphism in the limiting graph coordinates centered at zero. By spatial $C^1$ convergence, the projected approximating charts are invertible over a common smaller disk in $e^\perp$, uniformly on a fixed preceding time interval. The coverage in Lemma~\ref{lem:commoncompact} puts the terminal marked points on these sheets. On a fixed cylinder $B_a^n\times[-\delta,0]$ their outward normals converge uniformly to $e$. The convergence statement following Lemma~\ref{lem:parallel} yields $G_i(0,0)\to0$ along the final subsequence, contrary to $G_i(0,0)\geq\varepsilon_0$.
\end{proof}

\section{Past swept domains and backward thickness}\label{sec:backward}
\subsection{Classification of past swept domains}\label{subsec:swept}

\begin{proof}[Proof of Theorem~\ref{thm:main}\textup{(i)}]
Suppose $\mathcal U\ne\R^{n+1}$. Fix $p\in M_0$. Convex separation supplies a unit vector $e$ and a finite $d\geq0$ such that $\mathcal U\subset\{y:\ip{y-p}{e}\leq d\}$. For $T_i\to\infty$ consider the parabolic rescaling
\[
 \Om^i_s=T_i^{-1/2}(\Om_{T_is}-p),\qquad s\leq0.
\]
The bounds \eqref{eq:assumptions} are preserved and the marked speed becomes
\[
 G_i(0,0)=\sqrt{T_i}\,G(p,0)\longrightarrow\infty.
\]
By Section~\ref{subsec:conventions}, $0\in\Om^i_s$ for every $s<0$ and $0\in M^i_0$. Lemma~\ref{lem:convexcompact} gives a locally Hausdorff convergent subsequence $\overline\Om^i_{-1}\to C$. The rescaled halfspace bound gives
\[
 0\in C\subset\{y:\ip{y}{e}\leq0\}.
\]
Thus $0\in\partial C$. If $C$ had nonempty interior, Corollary~\ref{cor:speeddecay} would give $G_i(0,0)\to0$, contradicting the marked speed above.

Since $C$ has empty interior and contains zero, a rotation puts its affine hull in the horizontal plane $\{z=0\}$. Fix the constants $\beta,R$ in Lemma~\ref{lem:thin}. Local Hausdorff convergence gives, for all sufficiently large $i$,
\[
 \Om^i_{-1}\cap B_{R/\sqrt 2}(0)\subset\{|z|\leq\beta/\sqrt 2\}.
\]
Indeed, a violating sequence in the bounded ball would have a limit in $C$ with $|z|\geq\beta/\sqrt 2$. Fix one such $i$, truncate at time $-1/2$, and rescale by $\sqrt 2$. The resulting domains
\[
 \widehat\Om_s=\sqrt 2\,\Om^i_{-1/2+s/2},\qquad s\leq0,
\]
satisfy $0\in\widehat\Om_0$ and $\widehat\Om_{-1}\cap B_R(0)\subset\{|z|\leq\beta\}$. Lemma~\ref{lem:thin} gives a finite-width open slab as their past swept domain. By nesting, truncation preserves the past swept domain, so this slab is the image of $\mathcal U$ under a similarity. This proves the assertion.
\end{proof}

\subsection{Backward thickness and normalized speed control}
The next three estimates convert entire exhaustion into local geometric control. The first gives an interior ball of the natural parabolic radius about a marked point at a sufficiently early time. A support-function estimate turns this backward thickness into a local speed bound.

The following estimate is the analogue of the paraboloid estimate in \cite[Proposition~4.3]{BLL}.
\begin{lemma}[Backward thickness estimate]\label{lem:paraboloid}
There is $\eta=\eta(n,K,\Lambda)>0$ such that every entire convex ancient solution with the fixed bounds $K,\Lambda$ satisfies
\[
 B_{\eta\sqrt{t_0-t}}(p)\subset\Om_t
 \quad\text{if }p\in M_{t_0},\qquad
 t\leq t_0-G(p,t_0)^{-2}.
\]
\end{lemma}
\begin{proof}
We use the distance-function compactness and persistence of compact interior subsets in Lemma~\ref{lem:convexcompact}.

\emph{Step 1. Normalization and the past limit.}
If there were no such uniform $\eta$, there would be flows $\{\Om^i_t\}$ with admissible cones and speeds $(\Gamma_i,G_i)$ sharing the bounds $K,\Lambda$, points $(p_i,t_i)$, and earlier times $s_i$ with
\[
 T_i:=t_i-s_i\geq G_i(p_i,t_i)^{-2},\qquad
 B_{i^{-1}\sqrt{T_i}}(p_i)\not\subset\Om^i_{s_i}.
\]
Translate $p_i$ and $t_i$ to zero and apply the parabolic scaling with spatial factor $T_i^{-1/2}$. By \eqref{eq:scaling} the marked speed is multiplied by $\sqrt{T_i}$. In the new variables these conditions become
\[
 0\in M^i_0,\qquad G_i(0,0)\geq1,
 \qquad \operatorname{dist}(0,M^i_{-1})\leq i^{-1}.
\]
Here zero lies strictly inside every domain at a negative time by Section~\ref{subsec:conventions}. In particular the failed ball inclusion gives the stated bound on the distance to the boundary. Scaling and truncating at $t_i$ preserve entire exhaustion and all the quantitative assumptions.

Extract a locally Hausdorff convergent subsequence
\[
 \overline\Om^i_{-1}\longrightarrow C_{-1}.
\]
Since $\operatorname{dist}(0,M^i_{-1})\to0$, nearest boundary points converge to zero. Lemma~\ref{lem:convexcompact} gives $0\in\partial C_{-1}$.

\emph{Step 2. Exclusion of dimensional collapse.}
If $C_{-1}$ had empty interior, the truncation at time $-1/2$ and rescaling by $\sqrt 2$ from Section~\ref{subsec:swept} would give flows satisfying the hypotheses of Lemma~\ref{lem:thin}. Their past swept domains would be finite-width slabs, contradicting the preservation of entirety under truncation and scaling. Thus $C_{-1}$ has nonempty interior.

\emph{Step 3. Contradiction by speed decay.}
Corollary~\ref{cor:speeddecay} applies to the full-dimensional limit with $0\in\partial C_{-1}$. It gives $G_i(0,0)\to0$, contradicting $G_i(0,0)\geq1$.
\end{proof}

The following estimate measures how much support distance a boundary point can lose over a given time interval. The estimate follows from the degree-one support-function identity.
\begin{lemma}[Support-function estimate]\label{lem:support}
If $p\in M_{t_0}$ and $B_R(p)\subset\Om_s$, $s<t_0$, then
\begin{equation}\label{eq:support}
 R\leq2(t_0-s)G(p,t_0).
\end{equation}
\end{lemma}
\begin{proof}
On $[s,t_0]$ set
\[
 u=\langle X-p,\nu\rangle,\qquad v=u+2(t-s)G.
\]
Since $p\in\overline\Om_t$ throughout this interval, the supporting-plane inequality gives $u\geq0$, and hence $v\geq0$. At time $s$, the stronger inclusion $B_R(p)\subset\Om_s$ gives $u\geq R$. The scalar identities from Section~\ref{sec:curvature} give
\[
 (\partial_t-\Lop)u=Qu-2G,
 \qquad (\partial_t-\Lop)G=QG,
\]
and therefore
\[
 (\partial_t-\Lop)v
 =Qu-2G+2G+2(t-s)QG=Qv\geq0.
\]
For $\varepsilon>0$, let
\[
 w_\varepsilon=v-R+
 \varepsilon\bigl(1+|X-p|^2+2nK(t-s)\bigr).
\]
By \eqref{eq:scalaridentities} and $\operatorname{tr}\dot G\leq nK$,
\[
 (\partial_t-\Lop)|X-p|^2=-2\operatorname{tr}\dot G\geq-2nK,
\]
so $(\partial_t-\Lop)w_\varepsilon\geq0$. Choose $L_\varepsilon\to\infty$ with $\varepsilon(1+L_\varepsilon^2)>R$. On the ambient restriction $|X-p|\leq L_\varepsilon$, $s\leq t\leq t_0$, the function $w_\varepsilon$ is positive on the lateral boundary, because $v\geq0$, and nonnegative on the initial boundary, because $v(\cdot,s)\geq R$. This space-time restriction is compact by Lemma~\ref{lem:spacetimeproper}. Smoothness gives bounded local coefficients there. Adding $\delta(t-s)$, $\delta>0$, gives a strict supersolution whose negative minimum would lie in the spatial interior at a time after $s$, contradicting the parabolic minimum principle; letting $\delta\downarrow0$ yields $w_\varepsilon\geq0$. Letting $\varepsilon\downarrow0$ at a fixed point gives $v\geq R$ everywhere. Finally $u(p,t_0)=0$, so evaluation at the marked terminal point proves \eqref{eq:support}.
\end{proof}

\begin{lemma}[Normalized local speed estimate]\label{lem:normalized}
There are $\rho>0$ and $C<\infty$, depending only on $n,K,\Lambda$, such that every entire convex ancient solution with the fixed bounds $K,\Lambda$ satisfies
\[
 0\in M_0,\quad G(0,0)=1
 \quad\Longrightarrow\quad
 \sup_{B_\rho(0)\times[-\rho^2,0]}G\leq C.
\]
The supremum is taken over boundary points of the flow in the displayed cylinder.
\end{lemma}
\begin{proof}
Decrease $\eta$ in Lemma~\ref{lem:paraboloid} so that $0<\eta\leq1$, and set
\[
 T=\frac{\eta^2}{64},\qquad r=\frac{\eta^2}{32},
 \qquad C=\frac8\eta.
\]
Suppose there were a point $x\in M_t$ with
\[
 |x|\leq r,\qquad -\frac{\eta^2}{128}\leq t\leq0,
 \qquad G(x,t)\geq C.
\]
Then $G(x,t)^{-2}\leq T$. Apply the backward thickness estimate at $(x,t)$ with earlier time $s=t-T$ to obtain
\[
 B_{\eta\sqrt T}(x)=B_{\eta^2/8}(x)\subset\Om_s.
\]
The triangle inequality and $|x|\leq\eta^2/32$ imply
\[
 B_{3\eta^2/32}(0)\subset B_{\eta^2/8}(x)\subset\Om_s.
\]
The support-function estimate at the normalized point $(0,0)$ now yields
\[
 \frac{3\eta^2}{32}
 \leq2(0-s)G(0,0)
 =2(T-t)
 \leq2\left(\frac{\eta^2}{64}+\frac{\eta^2}{128}\right)
 =\frac{3\eta^2}{64},
\]
a contradiction. Thus $G<C$ throughout this slightly larger rectangular cylinder. Take $\rho=r$. Since
\[
 \rho^2=\frac{\eta^4}{1024}\leq\frac{\eta^2}{128},
\]
the claimed parabolic cylinder lies within it.
\end{proof}

\section{Entirety and interior noncollapsing}\label{sec:conclusion}
\subsection{Automatic interior noncollapsing}
We first record the relation between tangent balls and the two-point quantity. Fix any point $x$ of a smooth convex slice and write $\nu=\nu(x)$. An interior ball of radius $q$ tangent at $x$ must have center $x-q\nu$. For every other boundary point $y$,
\[
 |y-(x-q\nu)|^2-q^2
 =|x-y|^2-2q\langle x-y,\nu\rangle.
\]
Thus its open interior avoids the boundary precisely when $q\mu(x)\leq1$. If this holds, the ball contains $x-\delta\nu$ for every sufficiently small $\delta>0$; those points lie in the domain by local smoothness. The open ball is connected and disjoint from the boundary, so it is entirely contained in the domain. Conversely, a contained open ball cannot contain a boundary point, and the same identity gives $q\mu(x)\leq1$. Smoothness bounds the two-point quotient near $x$, while $2/|x-y|$ bounds it away from $x$, so $\mu(x)<\infty$. Moreover $H>0$ follows from $0<G\leq KH$, and the quotient tends to a positive normal curvature along a suitable tangent direction, so $\mu(x)>0$. We have proved
\[
 r_{\mathrm{in}}(x)=\frac1{\mu(x)},
\]
and the ball of that radius is itself contained in the domain because it is open.

\begin{proof}[Proof of the forward implication in Theorem~\ref{thm:main}\textup{(ii)}]
\emph{Step 1. Normalization and the terminal limit.}
Fix $n,K,\Lambda$. If the estimate fails, there are entire flows with speeds $G_i$ on cones $\Gamma_i$ satisfying the hypotheses with these same constants, and marked points $(p_i,t_i)$ with
\[
 r^i_{\mathrm{in}}(p_i,t_i)G_i(p_i,t_i)<i^{-1}.
\]
Translate each marked point and its time to zero and apply the parabolic scaling \eqref{eq:scaling} with factor $G_i(p_i,t_i)$. The product of the inscribed radius and speed is invariant, so in the rescaled variables
\[
 0\in M^i_0,\qquad G_i(0,0)=1,
 \qquad r^i_{\mathrm{in}}(0,0)\longrightarrow0.
\]
The quantitative assumptions and entire exhaustion are preserved. Lemma~\ref{lem:normalized} and $|A_i|\leq\Lambda G_i$ give fixed speed and curvature bounds on a fixed ambient cylinder about zero. Rotate so that every marked normal is the same vector $e$. Lemma~\ref{lem:marked} supplies upper graphs $u_i$ on a fixed smaller cylinder, with
\[
 u_i(0,0)=0,\qquad Du_i(0,0)=0,
 \qquad u_i\to u,\quad Du_i\to Du
\]
uniformly on smaller closed cylinders. Pass also to a terminal locally Hausdorff limit
\[
 \overline\Om^i_0\longrightarrow C_0.
\]
Since the tangent plane at zero supports every approximating domain, $0\in C_0\subset\{x:\langle x,e\rangle\leq0\}$; in particular $C_0\ne\R^{n+1}$.

\emph{Step 2. Exclusion of dimensional collapse.}
If $C_0$ had empty interior, its affine hull would be a linear subspace of dimension at most $n$, since it contains zero. It contains the terminal limiting graph and hence its tangent plane $e^\perp$ at zero. Thus $\operatorname{aff}C_0=e^\perp$ and $u(\cdot,0)\equiv0$.

Each marked graph is the upper endpoint of its vertical fiber. Nesting therefore implies $u_i(x,t)\geq u_i(x,0)$ at earlier times on the common graph cylinder. Passing to the limit gives $u(x,t)\geq0$. The height inequalities and Lemma~\ref{lem:terminalrigidity}(2), applied with $\ell=0$, force $u=0$ throughout a fixed smaller past cylinder, including its terminal slice. The normals converge uniformly to $e$ on this cylinder, so the convergence statement following Lemma~\ref{lem:parallel} gives $G_i(0,0)\to0$, contradicting the normalization. Thus $C_0$ is full-dimensional.

\emph{Step 3. Exclusion of an additional boundary sheet.}
Choose $r>0$ and $z$ so that $\overline B_{2r}(z)\subset\operatorname{int}C_0$. Lemma~\ref{lem:convexcompact} gives $B_r(z)\subset\Om^i_0$ for all sufficiently large $i$. Apply Lemma~\ref{lem:commoncompact} on $[-1,0]$ with $\theta=1$. The resulting subsequence has the same terminal limit $C_0$. At $0\in\partial C_0$, the lemma gives upper graphs in the direction $v=-z/|z|$,
\[
 y=x+w_i(x)v,\qquad x\in B_b^{v^\perp}(0),
\]
with a common Hessian bound $|D^2w_i|\leq L$. For some fixed $a>0$ and all sufficiently large $i$, these graphs contain $M_0^i\cap B_a(0)$. In particular $w_i(0)=0$.

\emph{Step 4. Bounding the two-point quantity.}
The differential of the graph parametrization at zero sends $x\in v^\perp$ to the tangent vector $x+(Dw_i(0)\cdot x)v$, which is orthogonal to the marked normal $e$. Thus for $y=x+w_i(x)v\ne0$ with $|y|<a$, Taylor's formula gives
\[
 \begin{aligned}
 2\langle-y,e\rangle
 &=-2(e\cdot v)\bigl(w_i(x)-Dw_i(0)\cdot x\bigr)\\
 &\leq L|x|^2\leq L|y|^2.
 \end{aligned}
\]
For every other boundary point, Cauchy--Schwarz gives
\[
 \frac{2\langle-y,e\rangle}{|y|^2}
 \leq\frac2{|y|}\leq\frac2a.
\]
Thus, for all sufficiently large $i$ along the extracted subsequence,
\[
 \mu_i(0,0)\leq\max\{L,2/a\}<\infty,
\]
contradicting $\mu_i(0,0)=1/r^i_{\mathrm{in}}(0,0)\to\infty$.
\end{proof}

\subsection{Interior noncollapsing implies entirety}

\begin{proposition}[Interior noncollapsing implies entirety]\label{prop:noncollapsing-entire}
Let $M_t=\partial\Om_t$, $-\infty<t\leq0$, be a smooth proper embedded convex ancient hypersurface flow with inward normal speed $0<G\leq KH$ for some $K>0$. If
\[
 \inf_{t\leq0}\inf_{x\in M_t}r_{\mathrm{in}}(x,t)G(x,t)>0,
\]
then the flow is entire.
\end{proposition}
\begin{proof}
Write $r_{\mathrm{in}}G\geq\alpha_0>0$. Suppose $\mathcal U$ is proper. By convex separation, there are a unit vector $e$ and $a\in\R$ such that $\mathcal U\subset\{y:\ip{y}{e}\leq a\}$. Choose $B_\rho(z)\subset\Om_0$. By nesting, this ball is contained in every $\Om_t$. Let $q(t)=z+h(t)e$ be the upper endpoint of $\Om_t$ on the ray $z+[0,\infty)e$. Then $\rho\leq h(t)\leq a-\ip{z}{e}$. The supporting-plane inequality applied to $B_\rho(z)$ gives
\[
 h(t)\ip{\nu(q(t),t)}{e}
 =\ip{q(t)-z}{\nu(q(t),t)}\geq\rho.
\]
The ray is therefore transverse to $M_t$ at $q(t)$. The implicit function theorem and uniqueness of the endpoint give smoothness of $h$. Taking the normal component of $q'(t)$ gives
\[
 h'(t)\ip{\nu(q(t),t)}{e}=-G(q(t),t).
\]
Consequently $h$ is decreasing and has a finite past limit. In particular,
\[
 \int_{-\infty}^0 G(q(t),t)\,dt
 \leq\int_{-\infty}^0 -h'(t)\,dt
 =h(-\infty)-h(0)<\infty.
\]
Averaging on $[-2T_j,-T_j]$ for $T_j=2^j$ gives a time $t_j$ in that interval such that, with $q_j=q(t_j)$ and $G_j=G(q_j,t_j)$,
\[
 |t_j|G_j\leq2\int_{-2T_j}^{-T_j}G(q(t),t)\,dt\longrightarrow0.
\]

Put $\nu_j=\nu(q_j,t_j)$, $R_j=\alpha_0/(2G_j)$, and $c_j=q_j-R_j\nu_j$. Tangent balls along the inward normal are nested as their radii increase. Since $R_j<r_{\mathrm{in}}(q_j,t_j)$, we have $B_{R_j}(c_j)\subset\Om_{t_j}$. Also $R_j\to\infty$ and $|t_j|/R_j\to0$. The fixed-center sphere comparison \eqref{eq:spheres} gives, for all sufficiently large $j$,
\[
 B_{r_j}(c_j)\subset\Om_0,\qquad r_j^2=R_j^2-4nK|t_j|>0.
\]
Pass to a subsequence with $q_j\to q_\infty$ and $\nu_j\to\nu_\infty$. For any fixed $y$ with $\ip{y-q_\infty}{\nu_\infty}<0$,
\[
 \frac{|y-c_j|^2-r_j^2}{2R_j}
 =\ip{y-q_j}{\nu_j}
   +\frac{|y-q_j|^2+4nK|t_j|}{2R_j}
 \longrightarrow\ip{y-q_\infty}{\nu_\infty}<0.
\]
Thus $y\in\Om_0$. On the other hand, $\Om_0\subset\Om_{t_j}$ lies on the inner side of the supporting plane at $q_j$. Passing to the limit gives $\Om_0\subset\{y:\ip{y-q_\infty}{\nu_\infty}\leq0\}$. Since $\Om_0$ is open, the two inclusions identify it with the open halfspace $\{y:\ip{y-q_\infty}{\nu_\infty}<0\}$. Its boundary has $H=0$, contradicting $0<G\leq KH$.
\end{proof}

The upper bound in \eqref{eq:ell} permits the application of Proposition~\ref{prop:noncollapsing-entire} to the flows of Theorem~\ref{thm:main}. This completes the proof of part~(ii).

\begin{remark}[Collapse along a bounded transverse ray]\label{rem:slab-collapse}
Suppose a smooth proper embedded convex ancient flow with $0<G\leq KH$ sweeps out a slab of width $w$. Projecting each interior tangent ball onto the slab normal gives $r_{\mathrm{in}}(x,t)\leq w/2$ throughout space-time. Take a unit normal $e$ to a boundary plane of the slab and use the ray construction at the start of the proof of Proposition~\ref{prop:noncollapsing-entire}. This gives a bounded curve of boundary points $q(t)$ with integrable speed. The two-point formula for $\mu$ makes it lower semicontinuous along $q(t)$, since each distinct material comparison point gives a locally continuous quotient. Hence $r_{\mathrm{in}}=1/\mu$ is measurable there, and
\[
 \int_{-\infty}^0 r_{\mathrm{in}}(q(t),t)G(q(t),t)\,dt
 \leq \frac w2\int_{-\infty}^0G(q(t),t)\,dt<\infty .
\]
By the dyadic averaging in that proof, there are times $t_j\to-\infty$ such that, with $q_j=q(t_j)$ and $G_j=G(q_j,t_j)$,
\[
 |t_j|r_{\mathrm{in}}(q_j,t_j)G_j
 \leq\frac w2|t_j|G_j\longrightarrow0.
\]
Thus $r_{\mathrm{in}}(q_j,t_j)G_j=o(|t_j|^{-1})$ along this sequence in the fixed spatial and temporal normalization of the flow.
\end{remark}

\section{Examples}\label{sec:examples}
\subsection{A concave perturbation of mean curvature}
The first example illustrates a speed for which all the quantitative assumptions can be checked directly, including at a weakly convex point. Here $\sigma_2=\sum_{i<j}\kappa_i\kappa_j$ is the second elementary symmetric function of the principal curvatures.
\begin{corollary}\label{cor:eta}
For every fixed $\eta_0>0$, define the speed on $\Gamma=\{A:\operatorname{tr}A>0\}$ by
\[
 G_{\eta_0}=H+\eta_0\frac{\sigma_2}{H}.
\]
Every smooth proper embedded convex ancient $G_{\eta_0}$-flow on this cone sweeps out either $\R^{n+1}$ or a finite-width open slab. It is entire if and only if it is uniformly interior noncollapsing. In the entire case, $r_{\mathrm{in}}G_{\eta_0}\geq\alpha(n,1+\eta_0,1)$ throughout space-time.
\end{corollary}
\begin{proof}
The identity $2\sigma_2=H^2-|A|^2$ gives
\[
 G_{\eta_0}=(1+\eta_0/2)H-(\eta_0/2)\frac{|A|^2}{H}.
\]
This formula proves smoothness on $\Gamma$, orthogonal invariance, and degree-one homogeneity. Convexity of the quadratic-over-linear term follows from the directional second derivative
\[
 D^2\!\left(\frac{|A|^2}{H}\right)[B,B]
 =\frac2H\left|B-\frac{\operatorname{tr}B}{H}A\right|^2\geq0.
\]
Hence $G_{\eta_0}$ is concave.

To verify ellipticity on the whole chosen cone, diagonalize $A$ and put $r_i=\kappa_i/H$. Direct differentiation gives
\[
 \frac{\partial G_{\eta_0}}{\partial\kappa_i}
 =1+\frac{\eta_0}{2}
       \left((1-r_i)^2+\sum_{j\ne i}r_j^2\right)\geq1.
\]
These are the eigenvalues of the matrix representing $DG_{\eta_0}$, so its linearization is positive definite even when some $\kappa_i$ are negative. Along a convex solution, $0\leq\kappa_i/H\leq1$ and $|A|^2/H^2\leq1$. In the equivalent expression
\[
 \frac{\partial G_{\eta_0}}{\partial\kappa_i}
 =1+\eta_0\left(\frac12-\frac{\kappa_i}{H}
                    +\frac{|A|^2}{2H^2}\right)
\]
these inequalities yield the upper bound $1+\eta_0$. Also $\sigma_2\geq0$ and $|A|\leq H$ on nonnegative curvature vectors, whence
\[
 |A|\leq H\leq G_{\eta_0}.
\]
Thus the quantitative bounds in Theorem~\ref{thm:main} hold with $K=1+\eta_0$ and $\Lambda=1$. Every nonzero positive semidefinite matrix has $H>0$, so the same formula is smooth in a neighborhood of each such matrix.
\end{proof}

\subsection{\texorpdfstring{$\ell^p$}{lp}-norm speeds}
\begin{corollary}\label{cor:powermean}
Let $n\geq2$. For each finite $p>1$, define the speed on the cone of positive definite matrices by
\[
 G_p(A)=\bigl(\operatorname{tr}A^p\bigr)^{1/p}.
\]
Every smooth proper embedded strictly convex ancient $G_p$-flow sweeps out either $\R^{n+1}$ or a finite-width open slab. It is entire if and only if it is uniformly interior noncollapsing. In the entire case, $r_{\mathrm{in}}G_p\geq\alpha(n,1,\sqrt n)$ throughout space-time, with the same constant for all finite $p>1$. For $1<p\leq2$, one can use $\alpha(n,1,1)$.
\end{corollary}
\begin{proof}
For a positive definite matrix, $A^p$ is defined by diagonalizing $A$ and raising its positive eigenvalues to the power $p$. This defines a smooth orthogonally invariant spectral function on the positive definite cone; $G_p$ is positive and homogeneous of degree one. Differentiating the trace function gives
\[
 DG_p(A)=G_p(A)^{1-p}A^{p-1},\qquad
 \frac{\partial G_p}{\partial\kappa_i}
 =\left(\frac{\kappa_i}{G_p}\right)^{p-1}\in(0,1].
\]
Thus its linearization is positive definite with upper bound $1$. For $1<p\leq2$, the eigenvalues divided by $G_p$ lie in $[0,1]$, so the sum of their squares is bounded by the sum of their $p$th powers, which is one. Hence $|A|\leq G_p$ in this range. For $p>2$, H\"older's inequality gives
\[
 \sum_i\kappa_i^2\leq
 \left(\sum_i\kappa_i^p\right)^{2/p}n^{1-2/p}.
\]
Thus $|A|\leq n^{\max\{0,\,1/2-1/p\}}G_p$ for every finite $p>1$. Theorem~\ref{thm:main} applies with $K=1$ and the common bound $\Lambda=\sqrt n$, or with $\Lambda=1$ for $1<p\leq2$.
\end{proof}

The linearization can degenerate at the boundary of the positive definite cone. For
\[
 A_\varepsilon=\operatorname{diag}(1,\ldots,1,\varepsilon),
 \qquad 0<\varepsilon<1,
\]
the smallest linearization eigenvalue is
\[
 \min\operatorname{eig}DG_p(A_\varepsilon)
 =\left(\frac{\varepsilon}{(n-1+\varepsilon^p)^{1/p}}\right)^{p-1}
 \longrightarrow0.
\]
Differentiating once more with respect to the last diagonal entry gives
\[
 \frac{\partial^2G_p}{\partial\kappa_n^2}(A_\varepsilon)
 =(p-1)(n-1)\varepsilon^{p-2}
       (n-1+\varepsilon^p)^{1/p-2}.
\]
This second derivative is strictly positive for every $p>1$, which rules out concavity. For $1<p<2$ it diverges as $\varepsilon\downarrow0$, ruling out a $C^2$ extension to a neighborhood of $\operatorname{diag}(1,\ldots,1,0)$. Thus lower ellipticity can degenerate even among admissible matrices satisfying both quantitative bounds of the corollary.

For each finite $p>1$, shrinking round spheres of radius $r(t)=\sqrt{r(0)^2-2n^{1/p}t}$, $t\leq0$, give entire ancient $G_p$-flows. Their speed is $n^{1/p}/r$ and their enclosed balls exhaust $\R^{n+1}$ as $t\to-\infty$.

\section*{Declarations}

{\bf AI usage.} 
The authors used GPT-6 Pro (OpenAI), which suggested combining spatial $C^1$ compactness, scalar height rigidity, and the almost-parallel-normal estimate (Lemma~\ref{lem:parallel}) to deduce vanishing speeds along contradiction sequences without a uniform lower ellipticity bound. The authors take full responsibility for all arguments and the manuscript's accuracy and integrity.

{\bf Acknowledgements.}
W. Sheng was partially supported by the National Key R$\&$D Program of China (No. 2022YFA1005500) and the Natural Science Foundation of China under Grant No. 12571063.

\textbf{Conflict of interest.} The authors declare that they have no
conflict of interest.

\textbf{Data availability.} No datasets were generated or analysed
during the current study.




\begin{thebibliography}{99}
\bibitem{Andrews} B. Andrews,
\emph{Noncollapsing in mean-convex mean curvature flow},
Geom. Topol. \textbf{16} (2012), no.~3, 1413--1418.
\href{https://doi.org/10.2140/gt.2012.16.1413}{doi:10.2140/gt.2012.16.1413}.

\bibitem{ALM} B. Andrews, M. Langford, and J. McCoy,
\emph{Non-collapsing in fully non-linear curvature flows},
Ann. Inst. H. Poincar\'e C Anal. Non Lin\'eaire \textbf{30} (2013), no.~1, 23--32.
\href{https://doi.org/10.1016/j.anihpc.2012.05.003}{doi:10.1016/j.anihpc.2012.05.003}.

\bibitem{BL} R. H. Bamler and Y. Lai,
\emph{Classification of ancient cylindrical mean curvature flows and the Mean Convex Neighborhood Conjecture},
preprint (2025; revised 2026).
\href{https://arxiv.org/abs/2512.24524v2}{arXiv:2512.24524v2}.

\bibitem{BLL} T. Bourni, M. Langford, and S. Lynch,
\emph{Collapsing and noncollapsing in convex ancient mean curvature flow},
J. Reine Angew. Math. \textbf{801} (2023), 273--305.
\href{https://doi.org/10.1515/crelle-2023-0045}{doi:10.1515/crelle-2023-0045}.

\bibitem{BLT} T. Bourni, M. Langford, and G. Tinaglia,
\emph{Collapsing ancient solutions of mean curvature flow},
J. Differential Geom. \textbf{119} (2021), no.~2, 187--219.
\href{https://doi.org/10.4310/jdg/1632506300}{doi:10.4310/jdg/1632506300}.

\bibitem{BN} S. Brendle and K. Naff,
\emph{A local noncollapsing estimate for mean curvature flow},
Amer. J. Math. \textbf{146} (2024), no.~5, 1463--1468.
\href{https://doi.org/10.1353/ajm.2024.a937948}{doi:10.1353/ajm.2024.a937948}.

\bibitem{CLVM} A. Cogo, S. Lynch, and O. Vi\v{c}\'anek Mart\'inez,
\emph{Rotational symmetry of ancient solutions to fully nonlinear curvature flows},
preprint (2023; revised 2024).
\href{https://arxiv.org/abs/2310.08301v2}{arXiv:2310.08301v2}.

\bibitem{EH} K. Ecker and G. Huisken,
\emph{Interior estimates for hypersurfaces moving by mean curvature},
Invent. Math. \textbf{105} (1991), no.~3, 547--569.
\href{https://doi.org/10.1007/BF01232278}{doi:10.1007/BF01232278}.

\bibitem{HK} R. Haslhofer and B. Kleiner,
\emph{Mean curvature flow of mean convex hypersurfaces},
Comm. Pure Appl. Math. \textbf{70} (2017), no.~3, 511--546.
\href{https://doi.org/10.1002/cpa.21650}{doi:10.1002/cpa.21650}.

\bibitem{LL} M. Langford and S. Lynch,
\emph{Sharp one-sided curvature estimates for fully nonlinear curvature flows and applications to ancient solutions},
J. Reine Angew. Math. \textbf{765} (2020), 1--33.
\href{https://doi.org/10.1515/crelle-2019-0010}{doi:10.1515/crelle-2019-0010}.

\bibitem{Lynch} S. Lynch,
\emph{Uniqueness of convex ancient solutions to hypersurface flows},
J. Reine Angew. Math. \textbf{788} (2022), 189--217.
\href{https://doi.org/10.1515/crelle-2022-0022}{doi:10.1515/crelle-2022-0022}.

\bibitem{LR} S. Rengaswami and M. Langford,
\emph{Ancient pancake solutions to fully nonlinear curvature flows},
Amer. J. Math., to appear.
\href{https://arxiv.org/abs/2303.09078}{arXiv:2303.09078} (2023).

\bibitem{SW} W. Sheng and X.-J. Wang,
\emph{Singularity profile in the mean curvature flow},
Methods Appl. Anal. \textbf{16} (2009), no.~2, 139--156.
\href{https://doi.org/10.4310/MAA.2009.v16.n2.a1}{doi:10.4310/MAA.2009.v16.n2.a1}.

\bibitem{Tso} K. Tso,
\emph{Deforming a hypersurface by its Gauss-Kronecker curvature},
Comm. Pure Appl. Math. \textbf{38} (1985), no.~6, 867--882.
\href{https://doi.org/10.1002/cpa.3160380615}{doi:10.1002/cpa.3160380615}.

\bibitem{Wang} X.-J. Wang,
\emph{Convex solutions to the mean curvature flow},
Ann. of Math. (2) \textbf{173} (2011), no.~3, 1185--1239.
\href{https://doi.org/10.4007/annals.2011.173.3.1}{doi:10.4007/annals.2011.173.3.1}.

\bibitem{White2000} B. White,
\emph{The size of the singular set in mean curvature flow of mean-convex sets},
J. Amer. Math. Soc. \textbf{13} (2000), no.~3, 665--695.
\href{https://doi.org/10.1090/S0894-0347-00-00338-6}{doi:10.1090/S0894-0347-00-00338-6}.

\bibitem{White2003} B. White,
\emph{The nature of singularities in mean curvature flow of mean-convex sets},
J. Amer. Math. Soc. \textbf{16} (2003), no.~1, 123--138.
\href{https://doi.org/10.1090/S0894-0347-02-00406-X}{doi:10.1090/S0894-0347-02-00406-X}.

\end{thebibliography}
\end{document}